\documentclass[fleqn,authoryear]{elsarticle}
\usepackage[margin=2.4cm]{geometry}
\graphicspath{{figures/}{figures/Appendix_Test_Illustration/}}
\usepackage{hyperref}
\usepackage{float}
\usepackage{caption}
\usepackage{verbatim} 

\usepackage{natbib} 
\restylefloat{figure}
\floatstyle{plaintop} 
\restylefloat{table}
\usepackage{xcolor} 
\definecolor{navy}{RGB}{0,0,128}
\definecolor{sky}{RGB}{135,206,235}
\definecolor{textgray}{RGB}{80,80,80}
\definecolor{softgray}{RGB}{200,200,200}
\definecolor{softblue}{RGB}{100,149,237}
\usepackage{colortbl} 
\usepackage{setspace}
\usepackage{amsmath}
\usepackage{amssymb}
\usepackage{tabularx}
\usepackage{booktabs} 
\usepackage{algorithm}
\usepackage{threeparttable}
\usepackage{algpseudocode}
\usepackage{threeparttable}
\usepackage{adjustbox}
\usepackage{multirow}
\usepackage{fancyhdr}  
\usepackage{booktabs}
\usepackage{siunitx}
\usepackage{hyperref}
\usepackage{amsmath}
\usepackage{booktabs}
\usepackage{hyperref}
\usepackage{pdflscape} 
\usepackage{makecell}
\usepackage{subcaption} 
\usepackage{threeparttable}
\usepackage{placeins} 
\usepackage{adjustbox}
\usepackage{tikz}
\usetikzlibrary{positioning,fit,backgrounds,arrows.meta,calc,shapes.geometric}

\makeatletter
\def\@authorsep{\par\vskip 6pt} 
\def\@addresssep{\par\vskip 6pt} 
\makeatother

\biboptions{authoryear}
\makeatletter
\providecommand{\ps@undefinedpagestyle}{}

\makeatother
\allowdisplaybreaks

\begin{document}
\begin{frontmatter}
\thispagestyle{empty}
%
%
%

\title{\huge From Traffic Learning to Reliable Electric Vehicle
Routing and Recharging: A Learning-Enhanced ALNS}


\author[label1]{Golman Rahmanifar\corref{cor1}}
\author[label2]{Mostafa Mohammadi}
\author[label1]{Tom Van Woensel}
\author[label2]{Magnus Stålhane}
\author[label3]{Natalia Isaenko}
\author[label3]{Gaetano Fusco}
\author[label3]{Chiara Colombaroni}

\cortext[cor1]{Corresponding author. Email: \href{mailto:g.rahmanifar@tue.nl}{g.rahmanifar@tue.nl}}

\address[label1]{Department of Industrial Engineering \& Innovation Sciences, Eindhoven University of Technology, The Netherlands}
\address[label2]{Department of Industrial Economics and Technology Management, Norwegian University of Science and Technology, Norway}  

\address[label3]{Department of Civil and Industrial Engineering, Sapienza University of Rome, Italy}

\title{\huge From Traffic Learning to Reliable Electric Vehicle
Routing and Recharging: A Learning-Enhanced ALNS}

\title{\huge The Operational Value of Learned
Traffic Information in Electric Vehicle
Routing and Recharging}

\begin{abstract}
Traffic uncertainty poses a particular challenge
for electric vehicle routing, where travel-time
fluctuations interact with customer time windows,
battery constraints, and recharging operations.
Historical traffic data can improve routing
reliability, but richer traffic representations
do not necessarily lead to better operational
decisions. This paper investigates which
characteristics of traffic uncertainty are worth
learning and how their operational value depends
on the flexibility of routing decisions and
the stage at which traffic information is incorporated into the
planning process. Using floating-car data from a real urban road
network, we learn time-dependent travel-time
patterns, their variability, and correlations
between travel-time fluctuations across roads.
We incorporate this information into a
learning-enhanced adaptive large neighborhood
search (ALNS) that optimizes vehicle routes,
charging-station visits, and departure times,
and further investigate physical path selection
between consecutive stops. Reliability is
assessed through customer lateness and route
infeasibility. Out-of-sample evaluation on seven unseen
traffic days shows that incorporating learned
uncertainty reduces the infeasible-route rate
from 9.56\% to 2.02\%, compared with mean-based
planning with optimized departure times. 
When vehicle routes are held fixed, selecting
road-network paths between consecutive stops
independently based on historical mean costs
reduces travel costs but increases battery-related
route infeasibility. In contrast, route-aware
path selection reduces penalized operational
loss by 4.8\% relative to the free-flow
shortest-path baseline. Additional same-day
traffic information provides only limited
further improvements. The results highlight that the operational value
of traffic learning depends not only on what is
learned, but also on how that information is
used in routing decisions.
\end{abstract}


\end{frontmatter}


\section{Introduction}
\label{sec:introduction}

Urban logistics is being reshaped by two converging trends.
Demand for last-mile delivery is projected to grow by
78\% by 2030, adding roughly one-third more delivery
vehicles to the streets of the world's largest cities
\citep{wef2020lastmile}. At the same time, delivery fleets
are electrifying, with electrically chargeable vans
accounting for 11.2\% of new EU van registrations in
2025, up from 6.1\% a year earlier \citep{acea2026cvreg}.
Electric vehicle routing must therefore accommodate
customer time windows, battery limitations, and recharging
requirements in increasingly demanding urban operating
environments. Travel-time fluctuations further complicate
these decisions so that delays can affect subsequent deliveries,
charging schedules, and route feasibility. Although
time-dependent travel times capture expected congestion
patterns, they do not fully describe the uncertainty
that determines whether a planned route can be executed
reliably \citep{yuan2026evrptwbsu,han2025evrpuncertainty}.

Time dependence and uncertainty describe different
aspects of urban traffic. Time-dependent routing
accounts for predictable changes in travel times
over the day \citep{ichoua2003timedependent},
but an expected travel-time profile does not describe
how much conditions vary between days or how delays
on different road links occur together. 
For example, several links along a delivery route may
become congested on the same day. The resulting delays
accumulate, potentially causing late customer arrivals
or disrupting planned recharging stops, even when the
route appears feasible under average travel times.

Stochastic routing research has examined
the importance of spatial and temporal dependence
for evaluating uncertain travel times.
\citet{guo2019correlatedvrp} study the evaluation
of vehicle routes under correlated travel times,
while \citet{zhang2021scenario} examine scenario
construction for stochastic shortest paths in
real road networks, and approximate route-feasibility evaluations under
correlated, time-dependent travel times and
customer time windows \citep{bomboi2022stochastic}. Related studies
have considered physical path flexibility,
allowing alternative road-network paths between
consecutive service stops to be selected within
vehicle routing decisions under deterministic
and stochastic traffic \citep{huang2017pathflexibility}.
Learning-based approaches have also supported
vehicle routing through traffic prediction,
search guidance, and adaptive decisions
\citep{basso2021evrpml,basso2022dsevrl,
zhou2025learning}.

These developments highlight the importance of understanding how learned traffic information
can improve the reliability of electric vehicle routing decisions. Historical floating-car data
(FCD) can reveal expected travel-time patterns, variability, and dependence across roads. However, a richer representation of traffic
uncertainty need not produce better routes \citep{sadana2025contextual}.
Its operational value may depend on the
flexibility of routing and scheduling decisions,
including the choice of physical road-network
paths, and on when traffic information becomes
available. Consequently, the relevant question
is not only which characteristics of traffic
uncertainty are worth learning, but also where
and when this information should enter the
routing decision process.

This paper addresses these questions through a
learning-enhanced adaptive large neighborhood
search (ALNS) for time-dependent electric vehicle
routing and recharging. 
Historical FCD is used to learn time-dependent
travel-time patterns, dispersion, and a
network-wide measure of correlation between
travel-time fluctuations across road links.
These learned traffic characteristics inform
the evaluation of candidate routes, accounting
for customer lateness, battery feasibility,
and recharging operations. The ALNS uses this
evaluation to optimize customer routes,
charging-station visits under a full-recharge
policy, and departure times. We first assess how incorporating learned
traffic information into routing decisions
affects reliability under different levels
of decision flexibility and information detail.
We then investigate physical road-network
path selection between consecutive stops, comparing independently
specified paths with route-aware optimization
and decisions informed by an early same-day
traffic observation. Both fixed and reoptimized pre-dispatch plans are considered, with all policies evaluated on held-out traffic days. The contributions of this study are as follow:
\begin{enumerate}
\item We characterize time-dependent travel-time
uncertainty using historical FCD from a real urban
road network. Beyond expected travel times, we
estimate cross-day dispersion and a parsimonious
measure of cross-arc dependence, and examine their
spatial and temporal variation and stability. This provides an empirical assessment of
the stability of estimated travel-time
variability and correlations between
travel-time fluctuations across road links.

\item We develop a learning-enhanced, risk-aware ALNS
that incorporates historical traffic uncertainty
into electric vehicle routing, charging-station
selection, and departure-time optimization.
The framework uses estimated travel-time moments
to approximate customer lateness and route-level
service risk, while accounting for time-dependent
travel, battery constraints, and recharging
requirements. Departure times are optimized within
the search, allowing routing decisions to respond
to the learned information.

\item We quantify how the operational value of
learned traffic information depends on the
decisions available to the optimizer. A factorial
analysis separates learning from departure-time
flexibility, while controlled path-selection
experiments distinguish route-unaware fixed
paths from route-aware static optimization.
The results reveal that information improving
individual movements need not improve the
reliability of complete EV routes unless its
downstream operational consequences are
considered.

\item We investigate the additional value of
same-day traffic information and information-
adaptive physical path selection. By comparing
fixed pre-dispatch plans with reoptimized
first-stage decisions, signal-informed path
selection, and a perfect-information benchmark,
we distinguish the value of path flexibility
from that of additional traffic information.
The results identify when historical information
is sufficient and when further adaptation
provides measurable operational benefits.

\end{enumerate}

The remainder of the paper reviews the relevant
literature in Section~\ref{sec:literature} and
formulates the routing-and-recharging problem in
Section~\ref{sec:model}. The learning and optimization
framework and the ALNS are presented in
Section~\ref{sec:method},
followed by the experimental design. Section~
\ref{sec:traffic_empirical} examines the empirical
traffic information, and Section~
\ref{sec:computational_results} reports the
computational results.

\section{Literature Review}
\label{sec:literature}

This study builds on four main streams of research:
operationally realistic EV routing, stochastic
routing with correlated travel times, traffic
uncertainty estimation from historical observations,
and learning-enhanced routing and optimization. These streams provide the foundation for examining which characteristics of historical
traffic uncertainty are relevant to pre-dispatch
routing and recharging decisions.

\subsection{Operational realism as a foundation in EVRP}

The EVRP literature has moved well beyond foundational
models with limited range and simplified recharging
assumptions \citep{Schneider2014EVRPTW}. The reviews of
\citet{kucukoglu2021review} and \citet{xiao2021electric}
document variants with time windows, partial recharging
\citep{keskin2016partial}, heterogeneous fleets, and
increasingly detailed charging and energy representations.
As these elements mature, the relevant question becomes
how their interactions can be exploited when routing
and recharging decisions are shaped by recurrent
urban traffic. Charging realism illustrates the shift.
\citet{montoya2017nonlinear} demonstrate that nonlinear
charging functions materially affect route feasibility
and quality, establishing charging as an operationally
consequential modeling choice rather than an implementation
detail. \citet{nafstad2025branch} refine this conclusion
for the EVRPTW with heterogeneous recharging technologies,
finding that preserving technology heterogeneity matters
more than the exact shape of each recharging function,
and \citet{woo2024ecorouting} validate an energy-efficient
routing-and-charging framework in field experiments.

Time dependence and uncertainty are equally decisive.
Time-dependent travel times entered routing with the
FIFO-consistent model of \citet{ichoua2003time} and are
surveyed by \citet{gendreau2015tdvrp}; in the EV context
they additionally affect energy consumption.
\citet{lera2024bcp} solve the time-dependent EVRPTW
exactly, with congestion affecting both travel time
and battery discharge, and find that neglecting
time-dependent speeds distorts routing decisions
and generates infeasibilities, a substantial share
of which stem from battery-capacity violations
rather than timing alone. \citet{han2025evrpuncertainty}
address joint travel-time and energy uncertainty in
an adaptive robust framework, \citet{jeong2024adaptive}
report that adjustable recharging improves robust
performance under range uncertainty, and
\citet{keskin2021stochasticwaiting} find that modeling
stochastic waiting times at stations reduces
infeasibilities caused by station congestion.
This stream establishes that congestion,
charging dynamics, and uncertainty alter both
feasibility and cost. An important remaining question
is how historical traffic information should be
represented and used when these operational decisions
are made before dispatch.

\subsection{Correlated travel-time uncertainty
and stochastic route evaluation}

Representing uncertain travel times involves more
than estimating their marginal distributions.
Delays on different road links may occur together,
so the uncertainty accumulated along a route
depends on both individual travel-time variability
and dependence between links.

Stochastic and time-dependent routing with customer
time windows has also been studied using metaheuristics.
\citet{tas2014timedependent} incorporate stochastic,
time-dependent travel times and soft time windows
into a vehicle routing problem solved using tabu
search and ALNS. \citet{avraham2020datadriven}
use historical traffic scenarios in a time-dependent
traveling salesperson problem, developing exact
and ALNS solution methods and evaluating routes
under separate traffic scenarios. \citet{guo2019correlatedvrp} study vehicle routing
with space- and time-correlated stochastic travel
times, focusing on how high-dimensional dependence
can be represented through scenarios and incorporated
into objective-function evaluation. In related work,
\citet{zhang2021scenario} investigate scenario
construction for stochastic shortest paths in real
road networks, demonstrating that the choice of
scenario-generation method affects computational
efficiency and the stability of objective estimates.

For routing with customer time windows,
\citet{bomboi2022stochastic} develop approximate
feasibility evaluations under correlated,
time-dependent travel times. Their approach uses
a joint normal distribution and chance constraints
to account for uncertainty in customer arrival
times, including the effects of waiting.
This work is particularly relevant to efficient
risk evaluation within routing algorithms, where
a large number of candidate routes must be assessed. 
Uncertainty can therefore be represented through
marginal travel-time moments, such as the mean and
variance of individual arcs, approximations of
dependence between arcs, or scenarios that preserve
joint traffic variation. These alternatives differ
in the information they preserve and the effort
required to evaluate routing decisions. Their
relative value may also depend on the decisions
available to the optimizer. For pre-dispatch
electric vehicle routing, this raises the question
of whether additional dependence information
improves realized service reliability enough
to justify a more detailed representation.

Physical path selection provides another
decision dimension under uncertain traffic.
\citet{huang2017pathflexibility} incorporate
alternative road-network paths between
consecutive stops into time-dependent vehicle
routing and consider path selection as a
recourse decision under stochastic traffic.
Their work establishes the role of physical
path flexibility in routing, providing a
foundation for examining how learned traffic
information can support such decisions.

\subsection{Learning traffic uncertainty from
historical observations}

Urban traffic dependence can be learned in ways
that are both data-driven and interpretable.
\citet{li2021dynamicgraph} develop a dynamic
graph convolution model whose learned spatial
correlations adapt to evolving traffic states
and are consistent with upstream-downstream
propagation mechanisms, and
\citet{simonelli2025cbfr} use functional data
analysis to disentangle spatial associations
into demand-based, propagation-based, and
event-based components. A parallel probe-data
literature estimates urban travel times from
sparse floating car observations
\citep{ZhanHasanUkkusuriKamga2013,
JeneliusKoutsopoulos2013}, providing the
empirical basis on which such structure can
be learned at network scale.

Historical floating car data (FCD) can also
be used to characterize travel-time uncertainty
rather than expected conditions alone.
\citet{tulic2014reliability} estimate link-
and route-level travel-time reliability
from taxi FCD, considering temporal and
spatial correlations through a vector
autoregression framework. They find that
more complex models of temporal and spatial
dependence do not consistently improve
predictive accuracy.
\citet{bauer2019traveltime} investigate
link-level travel-time uncertainty and
cross-link correlations using floating
taxi observations, and evaluate their
implications for route travel-time
reliability. Much of this work focuses on estimating
traffic conditions or assessing travel-time
reliability rather than measuring the
incremental value of alternative uncertainty
representations for routing decisions made
before traffic conditions are observed.

\subsection{Learning-enhanced routing and
optimization support}

A further research stream brings machine
learning into EV routing, concentrated in
two directions. The first is predictive
learning for route evaluation.
\citet{basso2019energy} integrate detailed
road-level energy estimation into route
planning, and \citet{basso2021evrpml}
embed a Bayesian model of expected energy
consumption and its variance into a
two-stage, chance-constrained EVRP with
partial recharging. The second is
reinforcement learning for online control,
in which \citet{basso2022dsevrl} introduce
the dynamic stochastic EVRP and solve it
with safe reinforcement learning under
stochastic requests and uncertain battery
evolution. In the contextual-optimization taxonomy
of \citet{sadana2025contextual}, the first
direction corresponds to sequential learning
and optimization (SLO), where a predictor
is trained and its output passed to an
optimization model, whereas the second
is policy-based online control. These
approaches establish different ways of
incorporating learned information into
routing decisions, although their primary
focus is energy prediction or dynamic
control.

Another direction uses learning to strengthen
the optimization process itself.
\citet{zhou2025learning} classify ML-based
routing into construction-based and
improvement-based methods and observe
that improvement-based methods dominate
applied routing studies, and
\citet{karimi2022mlmeta} review how
machine learning supports metaheuristics
through algorithm selection, fitness
evaluation, initialization, and parameter
setting. Within this stream, \citet{sun2025contextual}
learn a factorized transition-weight matrix
from historical high-quality routes and
embed it into a TSP solver. 
In contrast, the present study uses historical
traffic observations to estimate uncertainty
for evaluating route sequences, charging-station
visits, and departure-time decisions. For ALNS specifically \citep{ropke2006alns},
\citet{voigt2025alns} reviews 211 VRP papers
and concludes that adaptive operator
selection alone is not sufficient, since
operator quality and problem-specific
design carry most of the performance.
Recent work consequently augments the
adaptive layer with learned control,
including deep-reinforcement-learning
selection of operators, parameters,
and acceptance criteria
\citep{reijnen2024dralns}, and DRL-based
operator and charging-strategy selection
for electric VRPs \citep{wang2024cevrpdrl}. These approaches use learning to influence
the search process, whereas the principal
role of learning in the present study is
to provide traffic uncertainty estimates
for evaluating candidate routing plans.
The additional value of risk-guided
search operators is examined separately.

The distinction between predictive accuracy
and decision quality is particularly
important in this setting.
\citet{elmachtoub2022smart} show why
improvements in prediction accuracy do
not necessarily translate into better
optimization decisions, while
\citet{sadana2025contextual} provide
a broader review of learning and
optimization under uncertainty.
Historical traffic information may be
estimated with increasing levels of
detail, but its operational value
depends on whether the resulting
representation changes decisions
and improves their realized performance.

This study follows a sequential
learning-and-optimization approach in which
historical FCD is used to estimate travel-time
variability and a network-wide measure of
correlation between travel-time fluctuations
across road links. Rather than learning
search-control policies, this information
enters the evaluation of candidate plans
within an ALNS for electric vehicle routing,
charging-station selection, and departure-time
optimization. We assess its operational value
along three dimensions: the detail of the
traffic representation, the routing decisions
that can use it, and the stage at which
information becomes available. Beyond
departure-time flexibility, we examine physical
path selection between consecutive stops,
distinguishing independently selected paths
from route-aware optimization. We also compare
static and signal-informed path decisions
under fixed and reoptimized pre-dispatch plans
to assess the additional value of same-day
traffic information. The resulting policies
are evaluated on held-out traffic days in
terms of operating cost and service reliability.

\section{Problem Statement and Mathematical Formulation}
\label{sec:model}

We consider an electric vehicle (EV) operator serving a set
of geographically dispersed customers from a depot. Each
customer has a delivery demand, a service duration, and
a specified time window. Vehicles have limited payload
and battery capacities and may visit charging stations
along their routes. Before the operating day, the operator
must determine which customers each vehicle serves, in
what order, which charging stations to visit, and when
each vehicle departs. These decisions must consider
delivery requirements, battery limitations, and the
time needed for travel, service, and recharging.

Vehicle movements take place on a physical road network.
Each movement between consecutive planned stops may
follow different sequences of road links, which can differ
in distance and travel time. Moreover, traffic conditions
vary across locations and times of day. The roads selected
for one movement can therefore affect not only its
travel time and energy consumption but also subsequent
customer arrivals and charging requirements. As a result,
routing decisions, departure times, and physical road
paths are interdependent.

Since routing plans are determined before
the operating day, the traffic conditions encountered
during their execution are uncertain.
Congestion varies from day to day, and travel-time
fluctuations on different roads may be correlated.
Consequently, a plan based only on expected travel
times may perform poorly under unfavorable traffic
conditions, resulting in late deliveries or battery
infeasibility.

The objective is to determine routing plans that
minimize expected penalized operational loss,
combining distance- and driving-time
costs with penalties for late customer visits and
route-feasibility violations.
When early same-day traffic information
becomes available, the operator may use these observations
to select physical paths between planned stops before
vehicle departure. This limited recourse accounts for
the consequences of path choices throughout the route,
while customer assignments, visit sequences,
charging-station visits, and departure times remain
unchanged. No further rerouting is considered during
vehicle operation.

We formulate the resulting stochastic EV routing
problem by explicitly representing the physical road
network, the pre-dispatch routing decisions, and their
traffic-dependent operational consequences.
The formulation also distinguishes the
information available when physical paths are selected.


\subsection{Physical Road Network, Routing Decisions, and Information}
\label{subsec:model_network}

Let $G^{\mathrm{road}}=(V^{\mathrm{road}},L)$ denote the directed physical
road network, where $V^{\mathrm{road}}$ is the set of road-network
nodes and $L$ is the set of directed road links connecting them.
The service-node set
$N=\{0\}\cup C\cup S\cup\{n+1\}$ consists of an origin depot,
customers $C$, charging stations $S$, and a return-depot copy.
The associated service network is
$G^{\mathrm{srv}}=(N,A)$, where an arc
$(i,j)\in A$ represents a movement between
consecutive planned stops that generally
traverses several directed road links. Customer $i$
has demand $q_i$, service time $s_i$, and time window $[a_i,b_i]$.
Vehicles have payload capacity $Q_m$, battery capacity $B_m$, and charging
and energy-consumption characteristics. The experiments use a homogeneous
fleet. For each service arc $(i,j)\in A$, let $\mathcal P_{ij}^{K}$ be a set of at most
$K$ directed, road-network-feasible physical
paths, each an ordered sequence of
road links.
It contains the original free-flow-time shortest path
$p^0_{ij}$ and alternative directed paths generated
using the road network and historical traffic information.
Thus, $\mathcal P_{ij}^{K}$ is a restricted set of candidate
paths, rather than all feasible paths between $i$ and $j$; $K$ bounds
the number considered for each service arc.
Let $D_p$ denote the distance of path $p$.

\begin{figure*}[h!]
\centering
\begin{minipage}[c]{0.35\textwidth}
\centering
\includegraphics[width=\linewidth]
{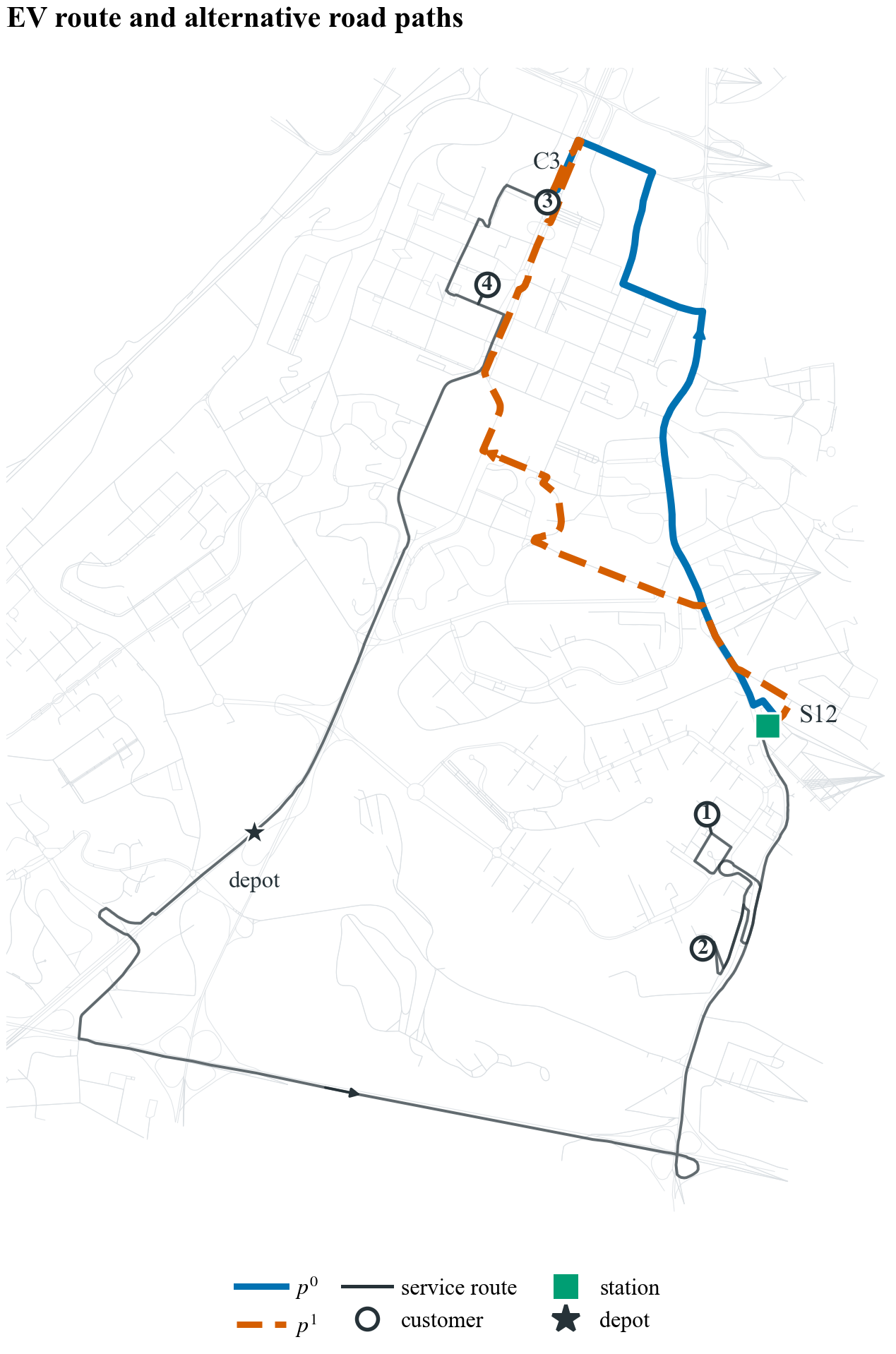}
\end{minipage}
\hfill
\begin{minipage}[c]{0.62\textwidth}
\centering
\includegraphics[width=\linewidth]
{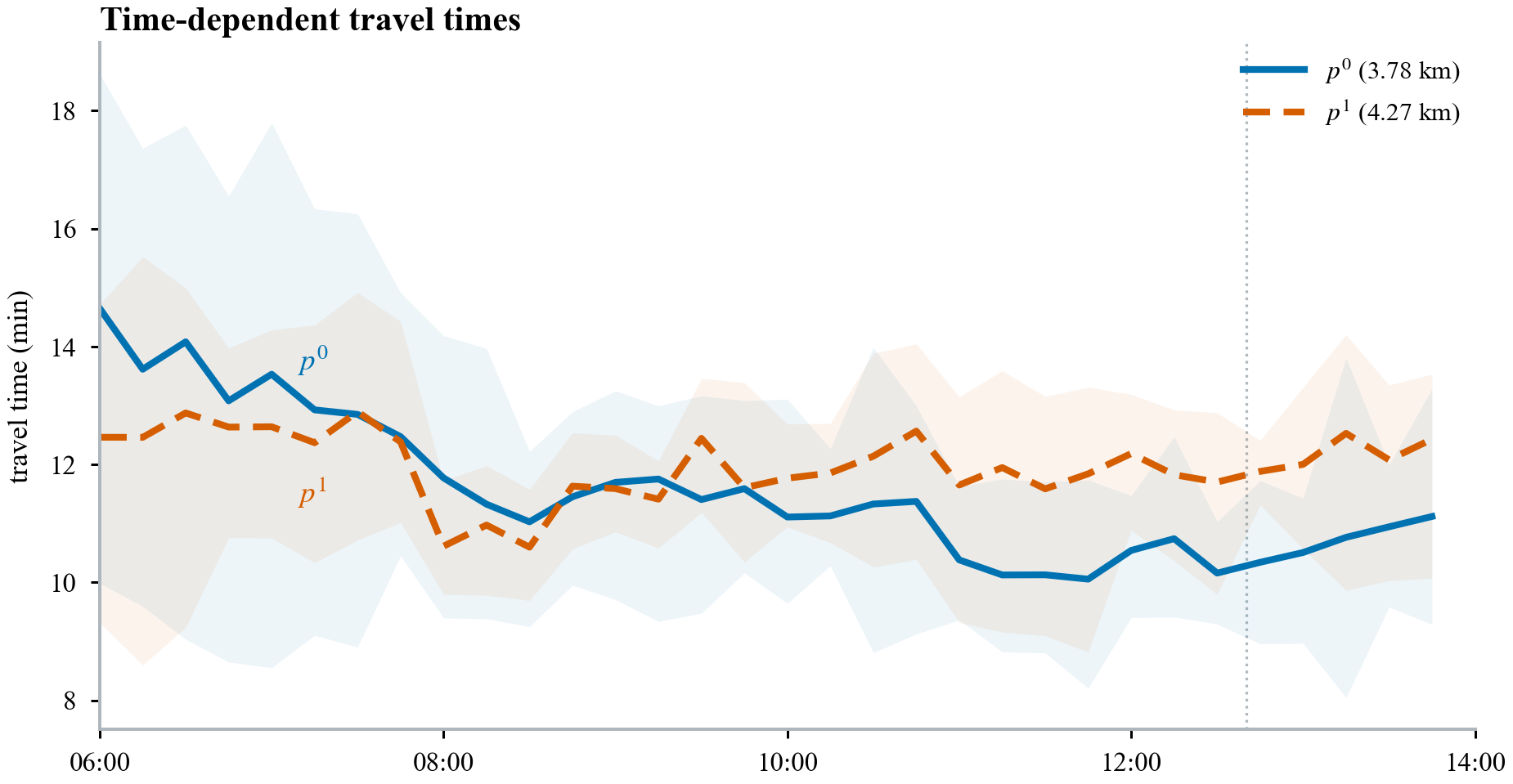}
\end{minipage}
\caption{Physical path choice under uncertain traffic.
(a) An EV route with two alternative road paths
between consecutive stops.
(b) Mean travel times and 10th-90th percentile
bands across 18 training days.}
\label{fig:problem_setting}
\end{figure*}

Figure~\ref{fig:problem_setting} illustrates the
relationship between vehicle routing and physical
path selection on the Rome road network. For the
same planned movement between a charging station
and a customer, the stored path $p^0$ (3.78 km)
and an alternative path $p^1$ (4.27 km) exhibit
different time-dependent travel times and variability. Although the alternative
is longer, it can be faster during certain
periods of the day. These differences can affect
subsequent customer arrivals, battery consumption,
and charging requirements without changing the
planned visit sequence. The example illustrates
why evaluating EV routes requires accounting for
both the physical paths followed and the
uncertainty in their travel times.

Travel times on these physical paths depend on the
time of day and uncertain traffic conditions.
We represent the operating day's joint,
time-dependent road-link traffic profile by
$\xi$, with unknown probability distribution
$\mathbb P$.

The pre-dispatch plan $z\in\mathcal Z$ specifies
vehicle assignments, customer and charging-station
sequences, and depot departure times $d_r$.
The feasible set $\mathcal Z$ accounts for customer
coverage, fleet availability, payload capacity,
and admissible departures. To represent these structural decisions, let $M$
denote the set of vehicle types and $\bar K_m$
the available number of vehicles of type $m$.
Let $\mathcal R_m$ be the set of structurally
allowed routes for vehicle type $m$, and
$\mathcal R=\bigcup_{m\in M}\mathcal R_m$.
Each candidate route $r$ consists of an ordered
sequence of service stops
$r=(v_0=0,v_1,\ldots,v_{H_r}=n+1)$,
an assigned vehicle type, and an admissible
departure time $d_r$. Physical road paths are
not included in the route definition. Let $\eta_{ir}$ equal one if route $r$ serves
customer $i$, and zero otherwise, and let
$\lambda_r$ indicate whether route $r$ is
selected. The structural route-selection constraints are
\begin{equation}
\begin{aligned}
&\sum_{r\in\mathcal R}\eta_{ir}\lambda_r=1,
&&\forall i\in C,\\
&\sum_{r\in\mathcal R_m}\lambda_r\leq\bar K_m,
&&\forall m\in M,\\
&\lambda_r\in\{0,1\},
&&\forall r\in\mathcal R.
\end{aligned}
\label{eq:model_set_partitioning}
\end{equation}
Together with structural route eligibility, these constraints
define $\mathcal Z$, with $z=z(\boldsymbol\lambda)$ formed by the selected
routes. The expected-loss objective is given in
Section~\ref{subsec:model_stochastic}.
Traffic-dependent arrival
times, battery states, charging requirements,
and violations are instead determined by the
route-execution model in
Section~\ref{subsec:model_loss} and incorporated
into the operational loss. For a selected plan $z$, the set of possible
physical path combinations is

\begin{equation}
\mathcal P^{K}(z)=
\prod_{r\in R(z)}
\prod_{h=0}^{H_r-1}
\mathcal P_{v_hv_{h+1}}^{K},
\label{eq:model_path_set}
\end{equation}
where $R(z)$ denotes the set of routes in plan $z$,
and both products denote Cartesian products of sets.
The inner product combines candidate physical paths
across consecutive legs of each route, while the
outer product combines these selections across all
routes in the plan. Thus, each element $\mathbf p\in\mathcal P^K(z)$
specifies one physical path for every leg of every
route. These paths are evaluated jointly within
each route because their effects on travel time
and energy consumption propagate to subsequent stops.
Historical traffic information is available when $z$ is
chosen. In the signal-informed setting, an early same-day traffic signal $H$
provides partial information about $\xi$. The operator then selects
$\mathbf p(H)\in\mathcal P^K(z)$ before vehicle departure, while the
pre-dispatch plan $z$ remains unchanged. No further en-route path
adjustments are made.

\subsection{Time-Dependent Route Execution and Realized Loss}
\label{subsec:model_loss}

For a given pre-dispatch plan $z$, physical path vector
$\mathbf p$, and traffic realization $\xi$, route execution
determines travel times, customer arrivals, battery states,
and charging requirements. For readability, dependence on
$(z,\mathbf p,\xi)$ is omitted from intermediate route states
and violation counts, but retained explicitly in travel-time,
energy-consumption, and loss functions. If road link $e$ is entered at time $t$, let
$\tau_e(t;\xi)$ denote its travel time under $\xi$.
For a physical path $p=(e_1,\ldots,e_k)$,
let $u_j$ denote the entry time into its $j$th
link. Travel times are propagated sequentially:
\begin{equation}
\begin{aligned}
u_1 &= t,\\
u_{j+1} &= u_j+\tau_{e_j}(u_j;\xi),
\qquad j=1,\ldots,k,\\
T_p(t;\xi) &= u_{k+1}-t.
\end{aligned}
\label{eq:model_path_time}
\end{equation}
Let $\varepsilon_p(t,m,\ell;\xi)$ denote the energy
consumed by vehicle $m$ on path $p$, departing at
time $t$ with load $\ell$. This depends on path
distance, travel time, and the vehicle's energy-
consumption characteristics. 
For route $r$, let $m=m(r)$ denote its assigned
vehicle type. At stop $v_h$, let $A_{rh}$, $t_{rh}$,
and $t_{rh}^{+}$ denote arrival, service-start,
and departure times, respectively. Let $E_{rh}$
denote battery energy upon arrival and $\ell_{rh}$
the remaining load after service at that stop.
The initial states are
\(
t_{r0}^{+}=d_r,
E_{r0}=B_m,
\ell_{r0}=\sum_{h=1}^{H_r-1}q_{v_h}.
\)

For noncustomer nodes, demand and service duration
are zero, and no customer time window is imposed.
At each charging-station visit, the vehicle
recharges to full battery capacity using its
nonnegative recorded state of charge. The energy
added and charging duration are
\begin{equation}
\chi_{rh}=B_m-E_{rh},
\qquad
\gamma_{rh}=\frac{3600\chi_{rh}}{P_{v_h}},
\qquad v_h\in S,
\label{eq:model_charging}
\end{equation}
where energy is measured in kWh, charging power
in kW, and time in seconds. At other stops,
$\chi_{rh}=\gamma_{rh}=0$. For consecutive stops, route execution follows
\begin{equation}
\begin{aligned}
A_{r,h+1}
&=t_{rh}^{+}
+T_{p_{rh}}(t_{rh}^{+};\xi),\\
t_{r,h+1}
&=\max\{a_{v_{h+1}},A_{r,h+1}\},\\
t_{r,h+1}^{+}
&=t_{r,h+1}+s_{v_{h+1}}
+\gamma_{r,h+1},\\
\widetilde E_{r,h+1}
&=E_{rh}+\chi_{rh}
-\varepsilon_{p_{rh}}
(t_{rh}^{+},m,\ell_{rh};\xi),\\
\delta_{r,h+1}
&=\max\{0,-\widetilde E_{r,h+1}\},\\
E_{r,h+1}
&=\max\{0,\widetilde E_{r,h+1}\},\\
\ell_{r,h+1}
&=\ell_{rh}-q_{v_{h+1}}.
\end{aligned}
\label{eq:model_propagation}
\end{equation}

Here, $\widetilde E_{r,h+1}$ denotes the battery
energy before the state of charge is set to zero if negative, $\delta_{r,h+1}$
the energy shortfall, and $E_{r,h+1}$ the
nonnegative battery state used for subsequent
operations. For charging stations and depot nodes, the
time-window lower bound is taken as zero.
Early customer arrivals may wait until the
beginning of the time window, without incurring
a separate waiting cost. Battery shortfalls
are recorded as violations, but route evaluation
continues with the state of charge set to zero.
Subsequent charging replenishes the battery
from this truncated state. Such routes remain
classified as infeasible, while downstream
arrival times and violations are still evaluated.
All travel, waiting, service, and charging
durations are expressed in seconds.
The realized generalized travel cost is
\begin{equation}
C(z,\mathbf p,\xi)=
\sum_{r\in R(z)}
\sum_{h=0}^{H_r-1}
\left[
w_D D_{p_{rh}}
+w_T T_{p_{rh}}(t_{rh}^{+};\xi)
\right],
\label{eq:model_cost}
\end{equation}
where $w_D$ and $w_T$ are the distance and driving-time
weights, respectively. Since minimizing generalized driving
cost alone may favor routes that are unreliable under
uncertain traffic, we incorporate penalties for service
and feasibility violations. Let $N_{\rm late}$ denote
the number of late customer visits, $N_{\rm inf}$ the
number of infeasible routes, $N_{\rm bat}$ the number
of battery-violating routes, and $N_{\rm ch}$ the
charging-related events recorded by the evaluation
procedure. The resulting penalized operational loss is
\begin{equation}
\begin{aligned}
\mathcal L(z,\mathbf p,\xi)
={}&C(z,\mathbf p,\xi)
+\alpha_L N_{\rm late}
+\alpha_I\frac{N_{\rm inf}}{|R(z)|}
+\alpha_B N_{\rm bat}
+\alpha_{\rm ch}N_{\rm ch}.
\end{aligned}
\label{eq:model_loss}
\end{equation}
The penalty coefficients determine the relative
importance of the recorded violations. All policies
are evaluated using the same loss definition and
penalty weights.

\subsection{Stochastic Planning and Information-Adaptive Recourse}
\label{subsec:model_stochastic}

The routing problem depends not only on uncertain traffic
conditions but also on whether physical paths can be
explicitly optimized and what information is available
when they are selected.
To distinguish these decisions, we formulate five
settings under the common feasible set $\mathcal Z$ and the realized
operational loss $\mathcal L$ in Eq.~\eqref{eq:model_loss}.
They differ only in the permitted physical path choices
and the information available when those choices are made.

When physical paths are predefined, the operator
optimizes the pre-dispatch plan $z$ without changing the paths.
Let $\mathbf p^0(z)$ denote the free-flow-time shortest path
for each service leg of plan $z$. The corresponding problem is
\begin{equation}
Z_0 =
\min_{z\in\mathcal Z}
\mathbb E_{\xi}
\left[\mathcal L(z,\mathbf p^0(z),\xi)\right].
\label{eq:model_penaltyrecourse}
\end{equation}
To distinguish path construction from route-aware
path optimization, we also consider a fixed-path reference in
which each service arc $(i,j)$ is assigned a path $p^M_{ij}$
selected independently using historical mean generalized
driving cost. Let $\mathbf p^M(z)$ collect these paths for plan $z$. Then
\begin{equation}
Z_M =
\min_{z\in\mathcal Z}
\mathbb E_{\xi}
\left[\mathcal L(z,\mathbf p^M(z),\xi)\right].
\label{eq:model_trainmean_fixed}
\end{equation}
In both settings, the paths are predetermined,
although their travel times and operational consequences
remain uncertain.

When alternative physical paths are available, the
operator can instead optimize their selection jointly
with the pre-dispatch routing plan.
If all decisions must be made before observing same-day traffic, the
static path-selection problem is
\begin{equation}
Z_S =
\min_{z\in\mathcal Z}
\min_{\mathbf p\in\mathcal P^K(z)}
\mathbb E_{\xi}
\left[\mathcal L(z,\mathbf p,\xi)\right].
\label{eq:model_static}
\end{equation}
Unlike the fixed-path formulations, this model
considers interactions between physical paths,
customer arrivals, and energy consumption when
selecting the path vector. However, the chosen
paths remain fixed across traffic realizations.

We next allow path choices to respond to an early
same-day traffic signal $H$, observed after the pre-dispatch
plan $z$ has been determined but before vehicle departure.
The signal may summarize, for example, observed deviations
from historical traffic patterns. It provides partial
information about the operating day's traffic profile $\xi$,
without revealing future conditions. For an observed signal
$H=h$, the operator selects the complete path vector
using the conditional distribution of $\xi$ given $h$.
Substituting this recourse decision directly into the
first-stage objective gives
\begin{equation}
Z_H =
\min_{z\in\mathcal Z}
\mathbb E_H\!\left[
\min_{\mathbf p\in\mathcal P^K(z)}
\mathbb E_{\xi}\!\left[
\mathcal L(z,\mathbf p,\xi)\mid H
\right]
\right].
\label{eq:model_signalrecourse}
\end{equation}
The outer expectation accounts for the signal
before it is observed, whereas the inner expectation
evaluates each path choice conditional on the observed signal.
Thus, $z$ cannot depend on $H$, and $\mathbf p(H)$ cannot
depend on future traffic not revealed by $H$.
All paths are committed before departure, with no
en-route adjustments.

To assess the potential value of additional traffic
information, we consider a perfect-information
benchmark in which physical paths are selected
with full knowledge of the operating day's traffic:
\begin{equation}
Z_{\rm PI}=
\min_{z\in\mathcal Z}
\mathbb E_{\xi}
\left[
\min_{\mathbf p\in\mathcal P^K(z)}
\mathcal L(z,\mathbf p,\xi)
\right].
\label{eq:model_oracle}
\end{equation}
Unlike $Z_H$, this benchmark allows path choices
to depend on the entire realization $\xi$, rather than only
on the early signal $H$. The pre-dispatch plan $z$ still
cannot depend on $\xi$. This is an offline benchmark,
not an implementable pre-departure policy.

\begin{figure*}[t]
\centering
\def\FigFamily{\normalfont}%
\def\FigTen{\FigFamily\fontsize{10}{12}\selectfont}%
\def\FigNine{\FigFamily\fontsize{9}{11}\selectfont}%
\definecolor{FigBlue}{HTML}{0F4C92}
\definecolor{FigTeal}{HTML}{007A85}
\definecolor{FigViolet}{HTML}{6A44AE}
\definecolor{FigSlate}{HTML}{5E6670}
\definecolor{FigInk}{HTML}{1C1C1C}%
\sbox0{%
\begin{tikzpicture}[
  x=1cm,y=1cm,
  group/.style={font=\FigTen,text=black,anchor=base west,
    inner xsep=0pt},
  stagehead/.style={font=\FigTen,anchor=base},
  stagesub/.style={font=\FigNine,text=black,anchor=base},
  rowlabel/.style={font=\FigTen,text=black,anchor=base west,
    inner xsep=0pt},
  rowsymbol/.style={font=\FigTen,anchor=base west,inner xsep=0pt},
  note/.style={font=\FigNine,text=black,anchor=base},
  footnote/.style={font=\FigNine,text=black,anchor=base west,
    inner xsep=0pt},
  chip/.style={rounded corners=0.25cm,minimum height=0.50cm,
    inner xsep=4pt,inner ysep=0pt,text height=7.6pt,text depth=2.6pt,
    font=\FigTen,line width=0.8pt},
  plan/.style={chip,draw=FigBlue,fill=FigBlue!10,text=FigBlue!85!black,
    minimum width=0.72cm},
  predef/.style={chip,draw=FigSlate,fill=white,text=black,
    minimum width=1.70cm},
  static/.style={chip,draw=FigBlue,fill=FigBlue!10,text=FigBlue!85!black,
    minimum width=1.70cm},
  signal/.style={chip,draw=FigTeal,fill=FigTeal!12,text=FigTeal!80!black,
    minimum width=1.70cm},
  hindsight/.style={chip,draw=FigViolet,fill=white,
    text=FigViolet!85!black,dash pattern=on 2.6pt off 1.6pt,
    minimum width=1.70cm},
  derive/.style={-{Stealth[length=4.6pt,width=3.6pt]},line width=0.8pt,
    draw=FigSlate},
  jointly/.style={{Stealth[length=4.6pt,width=3.6pt]}-{Stealth[length=4.6pt,width=3.6pt]},
    line width=0.8pt,draw=FigBlue},
  signalflow/.style={-{Stealth[length=5.6pt,width=4.4pt]},line width=1.1pt,
    draw=FigTeal},
  oracleflow/.style={-{Stealth[length=5.6pt,width=4.4pt]},line width=1pt,
    draw=FigViolet,dash pattern=on 3.5pt off 2.2pt},
  hold/.style={line width=1.4pt,draw=#1!45,line cap=round,
    -{Circle[length=4.2pt,color=#1]}}
]
\def\FxL{3.75}\def\FxA{7.95}\def\FxB{12.15}\def\FxR{16.40}
\def\FxZ{4.27}\def\FxP{6.72}\def\FxH{10.05}\def\FxPI{14.275}\def\FxE{16.20}
\def\FyI{6.30}\def\FyII{5.22}\def\FyIII{4.14}\def\FyIV{3.06}\def\FyV{1.74}

\node[group] at (0,8.10) {Decision setting};
\node[group] at (\FxL,8.10)
  {Information available and time of path commitment};
\node[stagehead,text=FigBlue]   at ({(\FxL+\FxA)/2},7.62) {Pre-day planning};
\node[stagehead,text=FigTeal]   at ({(\FxA+\FxB)/2},7.62) {Early traffic signal};
\node[stagehead,text=FigViolet] at ({(\FxB+\FxR)/2},7.62) {Full-day traffic};
\node[stagesub] at ({(\FxL+\FxA)/2},7.24) {Historical FCD};
\node[stagesub] at ({(\FxA+\FxB)/2},7.24) {$H$ observed};
\node[stagesub] at ({(\FxB+\FxR)/2},7.24) {$\xi$ Under perfect information};
\draw[FigBlue,line width=1.4pt] (\FxL,6.92)--(\FxA-0.07,6.92);
\draw[FigTeal,line width=1.4pt] (\FxA+0.07,6.92)--(\FxB-0.07,6.92);
\draw[FigViolet,line width=1.4pt,-{Stealth[length=6pt,width=5pt]}]
  (\FxB+0.07,6.92)--(\FxR,6.92);

\foreach \xx in {\FxA,\FxB}{
  \draw[FigInk!25,line width=0.45pt,line cap=round,dash pattern=on 0pt off 2.2pt]
    (\xx,1.22)--(\xx,6.80);
}
\draw[FigInk!32,line width=0.45pt,dash pattern=on 3pt off 2.2pt]
  (0,2.40)--(\FxR,2.40);

\foreach \yy/\colorname/\lab/\symbol in {
  \FyI/black/Free-flow fixed/$Z_0$,
  \FyII/black/Historical-mean fixed/$Z_M$,
  \FyIII/FigBlue/Static path choice/$Z_S$,
  \FyIV/FigTeal/Signal-informed/$Z_H$,
  \FyV/FigViolet/Perfect-information/$Z_{\mathrm{PI}}$
}{
  \node[rowlabel] at (0,\yy+0.072) {\lab};
  \node[rowsymbol,text=\colorname] at (0,\yy-0.40) {\symbol};
}

\node[plan]   (z0) at (\FxZ,\FyI+0.16) {$z$};
\node[predef] (p0) at (\FxP,\FyI+0.16) {$\mathbf p^0(z)$};
\draw[hold=FigSlate] (p0.east)--(\FxE,\FyI+0.16);
\draw[derive] (z0.east)--(p0.west);
\node[note] at (\FxP,\FyI-0.40) {predefined};
\node[plan]   (zm) at (\FxZ,\FyII+0.16) {$z$};
\node[predef] (pm) at (\FxP,\FyII+0.16) {$\mathbf p^M(z)$};
\draw[hold=FigSlate] (pm.east)--(\FxE,\FyII+0.16);
\draw[derive] (zm.east)--(pm.west);
\node[note] at (\FxP,\FyII-0.40) {predefined};
\node[plan]   (zs) at (\FxZ,\FyIII+0.16) {$z$};
\node[static] (ps) at (\FxP,\FyIII+0.16) {$\mathbf p$};
\draw[hold=FigBlue] (ps.east)--(\FxE,\FyIII+0.16);
\draw[jointly] ([xshift=1.2pt]zs.east)--([xshift=-1.2pt]ps.west);
\node[note] at (\FxP,\FyIII-0.40) {optimized with $z$};
\node[plan]   (zh) at (\FxZ,\FyIV+0.16) {$z$};
\node[signal] (ph) at (\FxH,\FyIV+0.16) {$\mathbf p(H)$};
\draw[hold=FigTeal] (ph.east)--(\FxE,\FyIV+0.16);
\draw[signalflow] (zh.east)--(ph.west);
\node[note] at (\FxH,\FyIV-0.40) {committed before departure};
\node[plan]      (zpi) at (\FxZ,\FyV+0.16) {$z$};
\node[hindsight] (ppi) at (\FxPI,\FyV+0.16) {$\mathbf p(\xi)$};
\draw[oracleflow] (zpi.east)--(ppi.west);
\node[note] at (\FxPI,\FyV-0.40) {offline only};

\draw[FigInk!25,line width=0.45pt] (0,1.05)--(\FxR,1.05);
\node[footnote] at (0,0.68)
  {$z$: vehicle assignments, stop sequences, and departure times};
\node[footnote,anchor=base east] at (\FxR,0.68)
  {$\mathbf p$: one path for each planned service leg};
\node[footnote,font=\FigNine\itshape] at (0,0.27)
  {All operational policies fix the service plan before the signal; no en-route rerouting.};
\end{tikzpicture}}%
\ifdim\wd0>\linewidth\resizebox{\linewidth}{!}{\usebox0}\else\usebox0\fi%
\caption{Decision timing and information available in the five stochastic EV routing formulations. The pre-dispatch plan $z$ is optimized before the operating day. Physical paths are either predefined ($Z_0,Z_M$), optimized in advance ($Z_S$), selected once after observing an early traffic signal ($Z_H$), or selected retrospectively with full-day traffic information ($Z_{\mathrm{PI}}$). The latter is an offline benchmark.}
\label{fig:model_decision_timing}
\end{figure*}
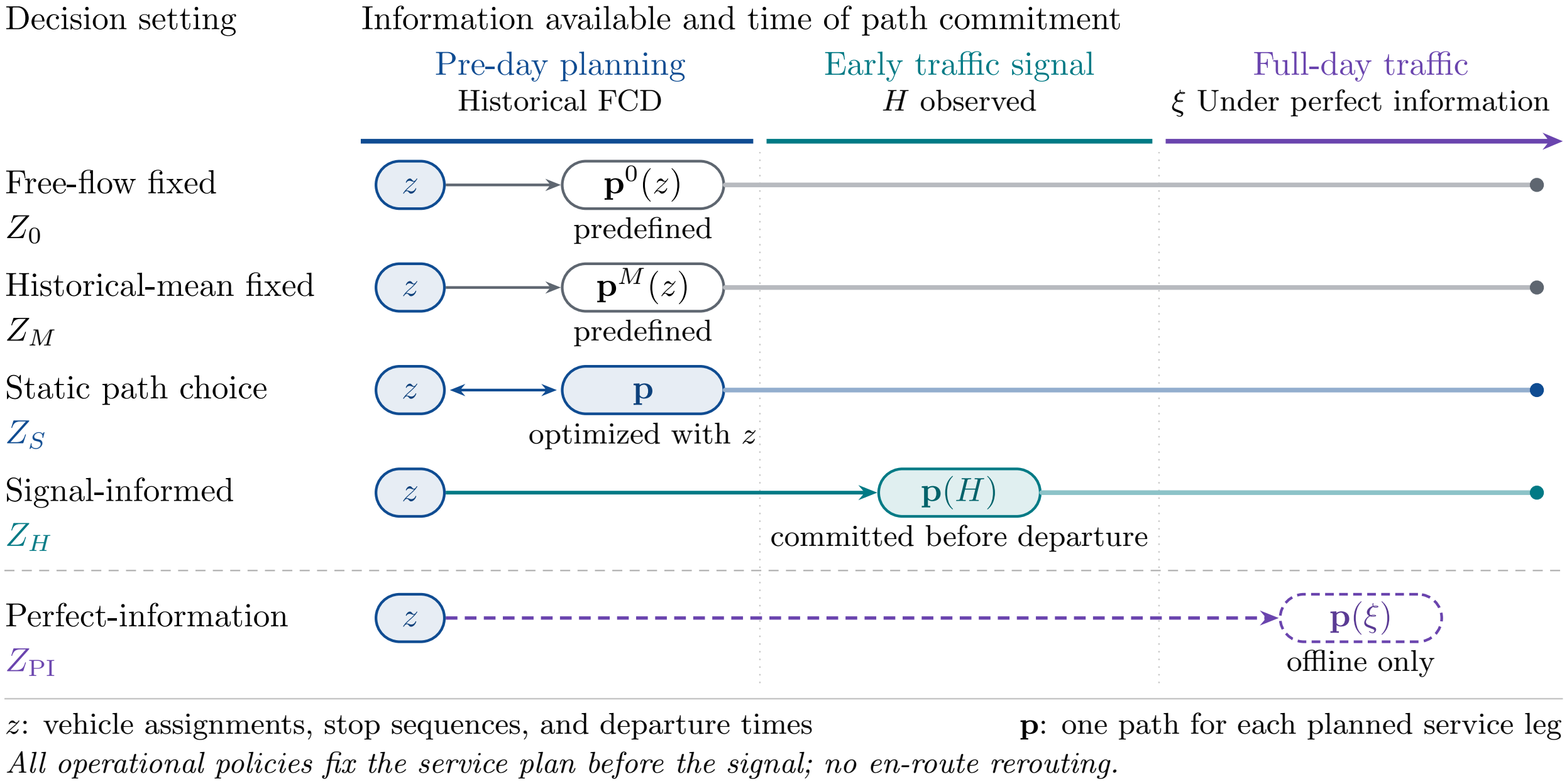

Figure~\ref{fig:model_decision_timing} summarizes
the decision timing and information available in
these five settings. Under the same traffic distribution
and loss function, their ideal optimal values satisfy
\begin{equation}
Z_{\rm PI}\leq Z_H\leq Z_S\leq\min\{Z_0,Z_M\},
\label{eq:model_nesting}
\end{equation}
provided that both predefined path vectors belong
to $\mathcal P^K(z)$ for every feasible plan $z$.
There is no general ordering between $Z_0$ and $Z_M$.
The inequalities concern ideal optimal values, not
necessarily the approximate policies evaluated out of sample.
Since the traffic distribution is unknown, historical FCD
are used to approximate these objectives, as described
in Section~4.

\section{Solution Methodology}
\label{sec:method}

The stochastic formulations in
Section~\ref{subsec:model_stochastic}
seek to minimize expected operational loss
under uncertain traffic conditions.
These expectations cannot be evaluated
directly because the underlying traffic
distribution and its conditional distribution
given an early traffic observation are
unknown. Moreover, joint optimization of
routing, recharging, departure times, and
physical paths is computationally demanding.

We address these challenges by learning
travel-time characteristics and constructing
historical traffic scenarios, which provide
computable approximations for evaluating
routing decisions. Moment-based and
scenario-based scores guide the ALNS in
constructing pre-dispatch plans, while
scenario-based optimization supports static
and signal-informed physical path selection.
A reduced-loss approximation is used when
first-stage planning anticipates subsequent
path choices. All resulting plans are
evaluated under held-out traffic conditions
using the complete operational loss defined
in Section~\ref{subsec:model_loss}.

\subsection{Traffic Learning and Planning Representations}
\label{subsec:traffic_learning_method}

Historical floating-car data (FCD) are
used to estimate time-dependent travel-time
characteristics and construct alternative
representations for evaluating routing
decisions. For each service arc $a$ and departure-time
bin $b$, let $\tau_a^{(d)}(b)$ denote the
travel time on training day $d$, obtained
from the underlying road-link observations.
The estimated mean and standard deviation
are
\begin{equation}
\begin{aligned}
\bar\tau_a(b)
&=\frac{1}{n_{\mathrm{tr}}}
\sum_{d\in\mathcal D_{\mathrm{tr}}}
\tau_a^{(d)}(b),\\
\widehat\sigma_a(b)
&=\sqrt{
\frac{1}{n_{\mathrm{tr}}-1}
\sum_{d\in\mathcal D_{\mathrm{tr}}}
\left(
\tau_a^{(d)}(b)-\bar\tau_a(b)
\right)^2
},
\end{aligned}
\label{eq:traffic_training_moments}
\end{equation}
where $\mathcal D_{\mathrm{tr}}$ is the
set of training days and
$n_{\mathrm{tr}}=|\mathcal D_{\mathrm{tr}}|$.
These estimates provide the expected travel
times and arc-specific variability used
in route evaluation.

To consider dependence between travel-time
fluctuations, we calculate relative deviations
$\delta_a^{(d)}(b)
=\tau_a^{(d)}(b)/\bar\tau_a(b)-1$.
A common correlation parameter
$\widehat\rho$ is obtained by averaging
pairwise Pearson correlations between
service-arc deviation series, pooled over
training days and time bins, and restricting
the result to $[0,1]$. This provides an
instance-level approximation of cross-arc
dependence without estimating a complete
correlation matrix. The mean travel times, standard deviations,
and common correlation parameter enter the
moment-based route evaluator described below.
To assess the value of additional information
detail, we also consider a network-wide
relative dispersion level, arc-specific
estimates, and historical traffic-day scenarios.
The scenarios preserve the observed joint
variation across arcs through their common
day alignment and support sample-average
evaluation. For the network-wide dispersion representation,
the arc standard deviation is approximated by
$\widehat\sigma_a^{\mathrm{flat}}(b)
=\bar\tau_a(b)\widehat s_{\mathrm{global}}$,
where $\widehat s_{\mathrm{global}}$
is the common relative dispersion level
estimated from the training data.

\subsection{Approximate Evaluation of Routing Decisions}
\label{subsec:risk_evaluation}
\label{subsec:scenario_evaluation}

The historical traffic estimates in
Section~\ref{subsec:traffic_learning_method}
are incorporated into two alternative
scores for evaluating candidate routing
plans. These scores guide optimization
without directly evaluating the complete
expected operational loss of Section~\ref{subsec:model_stochastic}.

A route satisfying its time windows under
expected travel times may become unreliable
when delays accumulate across successive arcs.
The route evaluator approximates customer
arrival-time distributions using the estimated
travel-time moments and common correlation
parameter. Consider a route $r=(v_0,\ldots,v_m)$
departing at $d_r$. Let $A_h$ denote the
uncertain arrival time at stop $v_h$, with
approximate mean $\mu_h$ and variance $V_h^{-}$.
Initially, $\mu_0=d_r$, and the variance
accumulators are zero. For each traversed
arc, the mean travel time and standard
deviation are evaluated at its expected
entry time. Let $\sigma_{h-1}$ denote the estimated
standard deviation for arc
$(v_{h-1},v_h)$. We maintain two
accumulators, $m_{1,h}$ and $m_{2,h}$,
corresponding to accumulated standard
deviations and variances, respectively.
Before waiting at stop $v_h$, they satisfy
\begin{equation}
\begin{aligned}
m_{1,h}^{-}
&=m_{1,h-1}^{+}+\sigma_{h-1},\qquad
m_{2,h}^{-}
=m_{2,h-1}^{+}+\sigma_{h-1}^{2},\qquad
V_h^{-}
=(1-\widehat\rho)m_{2,h}^{-}
+\widehat\rho\left(m_{1,h}^{-}\right)^2.
\end{aligned}
\label{eq:risk_variance}
\end{equation}

Here, superscripts $-$ and $+$
denote states before and after waiting,
respectively, with
$m_{1,0}^{+}=m_{2,0}^{+}=0$.
The common-correlation approximation
accounts for uncertainty accumulated
across successive arcs, including
their positive dependence. Waiting at customers modifies this
propagation. Approximating the arrival
time at customer $i=v_h$ by
$A_h\sim\mathcal N(\mu_h,V_h^{-})$,
the service-start time is
$W_i=\max\{A_h,a_i\}$,
where $a_i$ is the earliest service time.
Let $s_i^A=\sqrt{V_h^{-}}$ and
$z_i^a=(a_i-\mu_h)/s_i^A$.
For $V_h^{-}>0$, the first two
moments of $W_i$ are
\begin{equation}
\begin{aligned}
\mathbb E[W_i]
={}&a_i\Phi(z_i^a)
+\mu_h[1-\Phi(z_i^a)]
+s_i^A\varphi(z_i^a),\\[1mm]
\mathbb E[W_i^2]
={}&a_i^2\Phi(z_i^a)
+(\mu_h^2+V_h^{-})
[1-\Phi(z_i^a)]
+s_i^A(\mu_h+a_i)\varphi(z_i^a),
\end{aligned}
\label{eq:waiting_moments}
\end{equation}
where $\Phi$ and $\varphi$ denote the
standard normal cumulative distribution
and density functions. The variance after waiting is
$V_h^{+}=\mathbb E[W_i^2]
-\mathbb E[W_i]^2$.
The variance accumulators are rescaled
according to
\begin{equation}
\begin{aligned}
\alpha_h
&=\frac{V_h^{+}}{V_h^{-}},\qquad
m_{1,h}^{+}
=\sqrt{\alpha_h}\,m_{1,h}^{-},\qquad
m_{2,h}^{+}
=\alpha_h m_{2,h}^{-}.
\end{aligned}
\label{eq:waiting_rescaling}
\end{equation}

For a customer stop $v_h=i$, the expected
departure time is
$\mu_h^{+}=\mathbb E[W_i]+s_i$.
The expected arrival time at the next stop is
then updated using the estimated mean travel
time evaluated at this departure time. The waiting moments are exact under the
assumed normal arrival distribution,
whereas the rescaling is an approximation
that preserves the common-correlation
variance representation. When
$V_h^{-}=0$, waiting is evaluated
deterministically. At stops without
waiting, the accumulators remain
unchanged after arrival. Customer
service time is subsequently added
to the expected departure time. Using the arrival-time distribution
before waiting, the probability of
exceeding customer $i$'s latest
service time $b_i$ is
\begin{equation}
\widehat p_i^{\mathrm{late}}
=
1-\Phi\left(
\frac{b_i-\mu_h}{\sqrt{V_h^{-}}}
\right),
\label{eq:late_probability}
\end{equation}
with the deterministic lateness indicator
used when $V_h^{-}=0$. The probability of at least one late
customer on route $r$ is approximated by
\begin{equation}
\widehat p_r^{\mathrm{fail}}
=
1-\prod_{i\in C(r)}
\left(1-\widehat p_i^{\mathrm{late}}\right).
\label{eq:route_failure_probability}
\end{equation}

This approximation combines marginal
lateness probabilities as independent
events. Although cross-arc dependence
enters the arrival-time variance,
Eq.~\eqref{eq:route_failure_probability}
is not an exact joint failure probability.
It represents service failure due to
customer lateness, rather than battery
or charging violations. Let $R$ denote a candidate solution
with $|R|$ routes, and let
$C^{\mathrm{det}}(R)
=\sum_{r\in R}\kappa_r$
be its generalized nominal travel cost.
Temporary violations of time-window,
payload, and battery constraints are
denoted by $\mathcal V_T(R)$,
$\mathcal V_Q(R)$, and
$\mathcal V_B(R)$, respectively.
The moment-based ALNS search score is
\begin{equation}
\begin{aligned}
\mathcal S^{\mathrm{mom}}(R)
={}&C^{\mathrm{det}}(R)
+\lambda_T\mathcal V_T(R)
+\lambda_Q\mathcal V_Q(R)
+\lambda_B\mathcal V_B(R)
+\omega_L
\sum_{r\in R}\sum_{i\in C(r)}
\widehat p_i^{\mathrm{late}}
+\frac{\omega_F}{|R|}
\sum_{r\in R}\widehat p_r^{\mathrm{fail}}.
\end{aligned}
\label{eq:alns_score}
\end{equation}

The nominal penalties allow infeasible
intermediate solutions to be explored.
The additional terms penalize the
estimated number of late customers and
the proportion of routes with a
lateness-related service failure.
The coefficients $\omega_L$ and
$\omega_F$ control their respective
contributions. Deterministic ALNS uses
the same nominal evaluation with
$\omega_L=\omega_F=0$.

The probabilistic evaluator focuses on
arrival-time uncertainty. Charging visits
and durations are included in nominal
route evaluation, but charging duration
is not explicitly propagated in the
moment-based arrival-time recursion.
Battery and charging-related violations
are evaluated separately under realized
traffic conditions.

As an alternative to the moment-based
evaluation, we consider historical traffic
scenarios to estimate the consequences of
uncertain travel times. Candidate routes
are replayed under training-derived traffic
conditions, replacing analytical estimates
of service risk with scenario-based outcomes.

Let $\Omega$ denote the planning scenarios.
For a candidate solution $R$, let
$N_{\mathrm{late}}(R,\omega)$ and
$N_{\mathrm{inf}}(R,\omega)$ denote the
numbers of late customers and infeasible
routes under scenario $\omega$, respectively.
The scenario-based ALNS score is
\begin{equation}
\begin{aligned}
\mathcal S^{\mathrm{SAA}}(R)
={}&C^{\mathrm{det}}(R)
+\lambda_T\mathcal V_T(R)
+\lambda_Q\mathcal V_Q(R)
+\lambda_B\mathcal V_B(R)
+\frac{\omega_L}{|\Omega|}
\sum_{\omega\in\Omega}
N_{\mathrm{late}}(R,\omega)+\frac{\omega_F}{|R||\Omega|}
\sum_{\omega\in\Omega}
N_{\mathrm{inf}}(R,\omega).
\end{aligned}
\label{eq:scenario_score}
\end{equation}
Historical-day scenarios retain the joint
traffic conditions observed across road
links on each training day. Scenario replay
follows the time-dependent route propagation
in Section~\ref{subsec:model_loss},
including waiting, service, charging
duration, and energy consumption. The moment-based and scenario-based scores
differ in the scope of service risk.
The moment-based quantity
$\widehat p_r^{\mathrm{fail}}$
approximates failure due to customer
lateness, whereas
$N_{\mathrm{inf}}(R,\omega)$
also includes battery, payload, and
other route-feasibility violations
identified during scenario replay.
Consequently, these scores represent
different approximations of operational
risk rather than an isolated comparison
of dependence representations. 

\subsection{ALNS for Routing, Recharging, and Departure-Time Optimization}
\label{subsec:departure_optimization}
\label{subsec:alns_framework}
\label{subsec:alns_adaptation}

An ALNS solution $R$ represents the pre-dispatch
plan $z$ defined in Section~\ref{subsec:model_network},
including customer assignments, visit sequences,
charging-station visits, and departure times.
Physical paths remain fixed unless explicitly
optimized through the procedures in
Section~\ref{subsec:path_selection_method}. The ALNS uses the planning scores of
Section~\ref{subsec:risk_evaluation}
to compare candidate solutions. Its main
steps are summarized in
Algorithm~\ref{alg:learning_alns}.

\begin{algorithm}[h!]
\caption{Learning-enhanced adaptive large
neighborhood search}
\label{alg:learning_alns}
\begin{algorithmic}[1]
\Require Routing instance, traffic estimates
or training scenarios $\Omega$,
departure-time set $\mathcal D$,
operator sets $\mathcal O^{-},\mathcal O^{+}$,
iteration budget $I_{\max}$

\Ensure Best nominally feasible solution
$R^{\mathrm{best}}$ found

\State Construct an initial route solution $R^0$
\State Complete charging-station visits,
optimize departures, and evaluate $R^0$
\State $R^{\mathrm{cur}}\gets R^0$;
initialize $R^{\mathrm{best}}$
and operator weights

\For{$\nu=1,\ldots,I_{\max}$}
    \State Select destroy and repair operators
    $o^{-}\in\mathcal O^{-}$,
    $o^{+}\in\mathcal O^{+}$
    \State Remove selected customers from
    $R^{\mathrm{cur}}$ using $o^{-}$
    \State Reinsert customers using $o^{+}$
    to obtain $\widetilde R$
    \State Complete charging-station visits
    and update nominal route states
    \State Optimize admissible departure times
    and evaluate $\mathcal S(\widetilde R)$
    \State Accept or reject $\widetilde R$
    using simulated annealing
    \State Update $R^{\mathrm{cur}}$
    if the candidate is accepted
    \State Update $R^{\mathrm{best}}$
    if a feasible improvement is found
    \State Update operator statistics,
    weights, and temperature
\EndFor

\State \Return $R^{\mathrm{best}}$
\end{algorithmic}
\end{algorithm}

The ALNS modifies customer sequences and
charging-station visits while maintaining the
time-dependent route representation of
Section~\ref{sec:model}. Following each
modification, arrival times, vehicle loads,
and battery states are recalculated.
Charging-station visits may be introduced
to address battery shortfalls or removed
to reconsider existing choices. Under the
full-recharge policy, vehicles recharge to
battery capacity at each station visit,
subject to available battery headroom.
Thus, charging-station visits are optimized,
whereas recharge quantities follow the
specified charging policy. Departure times provide an additional means
of responding to time-dependent travel times
and their variability. For a fixed route and
charging plan, the ALNS evaluates every
admissible departure time $d\in\mathcal D$.
Changing the departure time alters the
traffic conditions encountered along the
route and, consequently, its expected
travel times, operating cost, and estimated
service risk. Let $\mathcal S_r(r,d;|R|)$
denote the contribution of route $r$,
departing at $d$, to the selected search
score for a solution containing $|R|$
routes. Its departure time is selected as
\begin{equation}
d_r^*
\in\arg\min_{d\in\mathcal D}
\mathcal S_r(r,d;|R|).
\label{eq:departure_opt}
\end{equation}
For a fixed set of routes, the search score
is separable in departure times conditional
on $|R|$. Exhaustive evaluation of the
departure-time grid therefore identifies
the best departure time for each route
under the selected score. Fixed-departure
experiments use a single reference time,
whereas flexible-departure experiments
consider the full admissible grid.
Selected departure times remain fixed
during out-of-sample evaluation.

The search begins with a constructive
insertion procedure that assigns customers
to routes, followed by charging-station
completion and departure-time optimization.
Each ALNS iteration applies a destroy
operator to partially remove the existing
solution and a repair operator to
reconstruct it. Table~\ref{tab:alns_operators}
summarizes the neighborhoods, with graphical
illustrations provided in ~\ref{app:alns_operators}.

\begin{table}[htbp]
\centering
\small
\caption{Destroy and repair operators used in the ALNS.}
\label{tab:alns_operators}
\begin{tabularx}{\textwidth}{llX}
\toprule
Family & Operator & Selection criterion \\
\midrule
Destroy & Random
& Randomly selected customers \\
Destroy & Worst-cost
& High marginal routing cost \\
Destroy & Related
& Spatial, temporal, and demand similarity \\
Destroy & Time-window conflict
& High contribution to time-window violations \\
Destroy & Route removal
& Customers assigned to a selected route \\
Destroy & Capacity overflow
& High contribution to payload violations \\
Destroy & Charging-station removal
& Existing charging visits \\
\midrule
Repair & Greedy insertion
& Minimum incremental insertion score \\
Repair & Regret-$k$
& Largest regret across insertion positions \\
Repair & Risk-greedy insertion
& Minimum incremental risk-aware score \\
\bottomrule
\end{tabularx}
\end{table}

Greedy insertion selects the least-cost
available insertion, whereas regret-$k$
prioritizes customers with fewer attractive
alternatives. Risk-greedy insertion evaluates
candidate positions using the moment-based
score in Eq.~\eqref{eq:alns_score}, allowing
estimated traffic variability and dependence
to influence route reconstruction. The principal method does not learn
operator-selection policies from historical
traffic data. A separate experimental
variant introduces a risk-guided destroy
operator that targets customers with the
highest estimated lateness probabilities.
This distinguishes the effect of using
traffic information in neighborhood
construction from its role in candidate
solution evaluation. The ALNS uses simulated annealing to accept
improving solutions and occasionally accept
deteriorating candidates to escape local
optima. For a candidate $\widetilde R$,
let
$\Delta\mathcal S=
\mathcal S(\widetilde R)
-\mathcal S(R^{\mathrm{cur}})$.
At iteration $\nu$, the acceptance
probability is

\begin{equation}
P_{\mathrm{accept}}=
\begin{cases}
1, & \Delta\mathcal S\leq 0,\\
\exp(-\Delta\mathcal S/\Theta^\nu),
& \Delta\mathcal S>0,
\end{cases}
\label{eq:alns_acceptance}
\end{equation}

where $\Theta^\nu$ denotes the
simulated-annealing temperature, reduced
according to a geometric cooling schedule.

Destroy and repair operators are selected
using adaptive weights. For operator
$o\in\mathcal O^\eta$, with
$\eta\in\{-,+\}$ denoting the operator
family, selection probabilities and
periodic weight updates are

\begin{align}
p_o^\eta
&=
\frac{\omega_o^\eta}
{\sum_{o'\in\mathcal O^\eta}\omega_{o'}^\eta},
\label{eq:operator_selection}\\
\omega_o^\eta
&\leftarrow
(1-\rho_{\mathrm{ALNS}})\omega_o^\eta
+\rho_{\mathrm{ALNS}}\Pi_o^\eta,
\label{eq:weight_update}
\end{align}

where $\Pi_o^\eta$ represents the
operator's aggregated performance reward
over the update interval, and
$\rho_{\mathrm{ALNS}}$ is the reaction
factor. Rewards distinguish new best
solutions, improvements to the current
solution, and accepted candidates.

\subsection{Physical Path Selection and Information-Adaptive Recourse}
\label{subsec:path_selection_method}

We extend the routing framework by allowing
alternative physical road-network paths
between consecutive stops. The candidate
path sets $\mathcal P_{ij}^K$ are constructed
from the directed road network using
free-flow, distance, and historical-mean
travel-time criteria. The original
free-flow shortest path is retained,
and alternatives are generated using
training information only. We first examine path selection with
the pre-dispatch plan $z$ fixed.
Static path selection minimizes the
average operational loss across training
days. When an early traffic signal $H=h$
is available, historical days receive
conditional weights
$\widehat\pi_d(h)$, and the path vector
is selected according to

\begin{equation}
\widehat{\mathbf p}_H(z,h)
\in\arg\min_{\mathbf p\in\mathcal P^K(z)}
\sum_{d\in\mathcal D_{\mathrm{tr}}}
\widehat\pi_d(h)
\mathcal L(z,\mathbf p,\xi_d).
\label{eq:method_conditional_paths}
\end{equation}

The weights are obtained from a Gaussian
kernel applied to the difference between
the observed signal and the corresponding
training-day signals. Kernel bandwidth
is selected by leave-one-out validation,
with uniform weights used when the
effective scenario sample is insufficient.
Static scenario-based selection is
recovered using uniform weights.
A perfect-information benchmark instead
selects paths using the realized traffic
day. This benchmark is evaluated offline
and is not a deployable policy. Path vectors are selected jointly within
each vehicle route. Small candidate
combinations are enumerated; larger ones
are handled by coordinate-wise improvement
followed by a pairwise improvement pass.
Under signal-informed selection, paths
are chosen once before departure, while
vehicle routes, charging visits, and
departure times remain fixed. To examine the interaction between routing
and path decisions, we also reoptimize
the first-stage plan using the ALNS. Because repeated evaluations of the complete
operational loss are computationally expensive,
the first-stage search uses the reduced-loss
surrogate

\begin{equation}
\begin{aligned}
\widetilde{\mathcal L}(z,\mathbf p,\xi)
={}&C(z,\mathbf p,\xi)
+\beta_L^{\mathrm{sur}}
N_{\mathrm{late}}(z,\mathbf p,\xi)
+\frac{\beta_F^{\mathrm{sur}}}
{|R_{\mathrm{ref}}|}
N_{\mathrm{inf}}(z,\mathbf p,\xi),
\end{aligned}
\label{eq:path_firststage_surrogate}
\end{equation}

where $\beta_L^{\mathrm{sur}}$ and
$\beta_F^{\mathrm{sur}}$ are penalty
weights for customer lateness and
route infeasibility, respectively, and
$|R_{\mathrm{ref}}|$ is the fixed
route-count normalization used during
first-stage search. The surrogate omits
the additional battery and charging
penalties of the complete operational
loss. Parameter settings are reported
in the computational experiments. Static planning minimizes the training-day
average of this surrogate over a common
path vector. Signal-aware planning
anticipates conditional path selection
within the first-stage search. Its
empirical recourse score is represented by
\begin{equation}
\widehat J_H^{\mathrm{sur}}(z)
=\frac{1}{n_{\mathrm{tr}}}
\sum_{s\in\mathcal D_{\mathrm{tr}}}
\min_{\mathbf p\in\mathcal P^K(z)}
\sum_{\substack{d\in\mathcal D_{\mathrm{tr}}\\d\ne s}}
\widehat\pi_d^{(-s)}(H_s)
\widetilde{\mathcal L}(z,\mathbf p,\xi_d),
\label{eq:firststage_empirical_recourse}
\end{equation}
where $H_s$ is the signal observed on
training day $s$ and
$\widehat\pi_d^{(-s)}(H_s)$ is the
conditional scenario weight estimated
without day $s$. The inner path-selection
problems are handled by the path-search
procedure described above. Leave-one-out
weights avoid conditioning a training day
on its own traffic observation. The
resulting pre-dispatch plans are evaluated
using their respective path-selection
policies and the complete realized loss
defined in Section~\ref{subsec:model_loss}.

\section{Experimental Design}
\label{sec:experimental_design}

The computational experiments examine the
operational value of historical traffic information
under different levels of decision flexibility
and information detail. We first assess the
effects of uncertainty-aware route evaluation
and departure-time optimization, then investigate
alternative traffic representations and physical
path selection. All comparisons are evaluated
under held-out traffic conditions to measure
their effects on realized operating cost and
service reliability.

\subsection{Traffic Data and Benchmark Instances}
\label{subsec:experimental_setting}
\label{sec:empirical_data}

The empirical study uses map-matched FCD from the EUR district of Rome, Italy,
covering May 2024. The directed road network
contains 5,987 links, of which 5,732 have
recorded observations. After quality filtering,
the dataset contains 110,211,654 probe records.
Observed speeds are aggregated by road link,
day, and 15-minute interval, using the median
speed and corresponding observation count.
Table~\ref{tab:traffic_data_summary} summarizes the resulting traffic dataset.

\begin{table}[htbp]
\centering
\caption{Characteristics of the EUR road network
and floating-car data.}
\label{tab:traffic_data_summary}
\begin{tabular}{lr}
\toprule
Statistic & Value \\
\midrule
Observation period & May 2024 \\
Calendar days & 31 \\
Directed road links & 5,987 \\
Links with FCD observations & 5,732 \\
Quality-filtered probe records & 110,211,654 \\
Processed link--day--time records & 5,030,076 \\
Temporal resolution & 15 min \\
Time bins per day & 96 \\
Training / validation / test days & 18 / 6 / 7 \\
\bottomrule
\end{tabular}
\end{table}

The data are divided into 18 training,
six validation, and seven held-out test days.
Training data provide the travel-time
characteristics and historical scenarios
used in planning, while validation data
support model selection. The test days
are excluded from estimation and calibration.
Because probe coverage is incomplete,
held-out traffic profiles combine directly
observed speeds with missing values completed
using training-derived temporal statistics
and, where necessary, network-level or
free-flow references.

Benchmark instances are constructed by
selecting depots, customers, and charging
stations from the directed road network.
The experiments consider five instance
sizes with 7, 10, 14, 20, and 40 customers.
The first three classes contain 3, 4,
and 5 charging stations, respectively,
and form the principal benchmark.
Each class combines tight and loose
customer time windows with binding and
loose battery conditions, yielding four
operating regimes. With 60 instances per
class and regime, the principal benchmark
comprises 720 instances. The 20- and
40-customer classes extend the analysis
to larger problems, with 30 instances
per class under tight time windows and
binding battery conditions. This design
allows the value of traffic information
to be examined across different levels
of operational flexibility and problem size.

\subsection{Planning Policies and Experimental Comparisons}
\label{sec:experimental_comparisons}
\label{subsec:additional_experiments}

We compare the value of learned traffic uncertainty
under different levels of departure-time flexibility,
traffic information, and physical path control.
Table~\ref{tab:computational_arms} summarizes the
six principal planning policies. D denotes
mean-travel-time planning and L denotes
uncertainty-aware planning; Fixed and Depart
indicate fixed and optimized departure times,
respectively. All policies share the same
routing-and-recharging framework and ALNS budget.

\begin{table}[htbp]
\centering
\small
\caption{Planning policies in the main benchmark.}
\label{tab:computational_arms}
\begin{tabular}{lll}
\toprule
Policy & Traffic information & Departure time \\
\midrule
D-Fixed & Mean travel times & Fixed \\
D-Depart & Mean travel times & Optimized \\
L-Fixed & Learned $\widehat\sigma,\widehat\rho$ & Fixed \\
L-Depart & Learned $\widehat\sigma,\widehat\rho$ & Optimized \\
L-Depart-flat & Network-wide dispersion & Optimized \\
Legacy & Congestion surcharge & Fixed \\
\bottomrule
\end{tabular}
\end{table}

The first four policies form a $2\times2$
factorial experiment separating the effects
of uncertainty information and departure-time
flexibility. L-Depart-flat tests the additional
value of arc-specific dispersion, while Legacy
provides a congestion-based reference.
The main benchmark comprises 720 instances,
with three ALNS seeds per policy. Additional
experiments examine larger instances with
20 and 40 customers.

To assess whether richer traffic representations
improve decisions, we compare learned moments
with common-factor scenarios (L-Depart-scen)
and historical-day sample-average approximation
(L-Depart-SAA). Independently shuffling historical
day assignments across arcs (L-Depart-SAA-shuf)
tests the value of preserving cross-arc traffic
alignment. A risk-guided destroy operator
(L-Depart-ops) examines whether learned risk
information also improves neighborhood search. We further investigate the value of physical
road-path flexibility through two complementary
experiments. In the controlled comparison
(Mode C), customer sequences, charging visits,
and departure times are held fixed; only the
physical paths connecting consecutive stops
may change. In the integrated planning comparison
(Mode P), these pre-dispatch decisions are
reoptimized to account for the available path
choices. Mode C therefore isolates the effect
of path selection on an existing plan, whereas
Mode P examines its value when route construction
can anticipate those choices.

Using $K=3$ candidate paths per service leg,
Mode C compares the original free-flow paths
(A0), independently selected historical-mean
paths (A0-TrainMean), and route-aware path
selection using historical means (A1-Mean)
or training-day scenarios (A1-SAA).
B-Signal selects paths using same-day traffic
observations available at 04:45 or 07:00,
while B-Oracle uses realized traffic as a
retrospective perfect-information benchmark. In Mode P, the suffix -P denotes a reoptimized
pre-dispatch plan. A0-SAA-P and A0M-SAA-P
retain free-flow and historical-mean fixed
paths, respectively, while A1-SAA-P incorporates
route-aware static path selection.
B-Signal-P anticipates signal-conditioned
path decisions, and B-Oracle-P provides a
non-deployable perfect-information reference.
Mode C covers 720 instances, while Mode P
uses 60 medium-sized instances with tight
time windows and binding battery constraints.
In both modes, paths are selected before
departure; same-day observations do not
alter the committed customer routes, charging
visits, or departure times.

All policies are evaluated under common
held-out traffic conditions using realized
operating cost, route infeasibility, late
customer visits, and penalized operational
loss. Matched comparisons, instance-level
confidence intervals, and Holm-adjusted
tests assess performance differences.
Additional sensitivity experiments examine
risk preferences, uncertainty estimates,
and departure-time resolution.

\section{Empirical Traffic Learning and
Decision-Relevant Uncertainty}
\label{sec:traffic_empirical}

Before examining the effects of traffic
information on routing and recharging
decisions, we assess the empirical
properties of travel-time uncertainty
estimated from historical FCD. The analysis
focuses on the stability of travel-time
dispersion, dependence between travel-time
fluctuations across arcs, and the
predictive and operational value of
same-day traffic observations. These
results establish which traffic
characteristics can support the planning
approximations introduced in
Section~\ref{sec:method}.

\subsection{Stability and Heterogeneity of
Travel-Time Dispersion}
\label{sec:traffic_learnability}

\begin{figure}[h!]
\centering
\includegraphics[width=0.88\linewidth]
{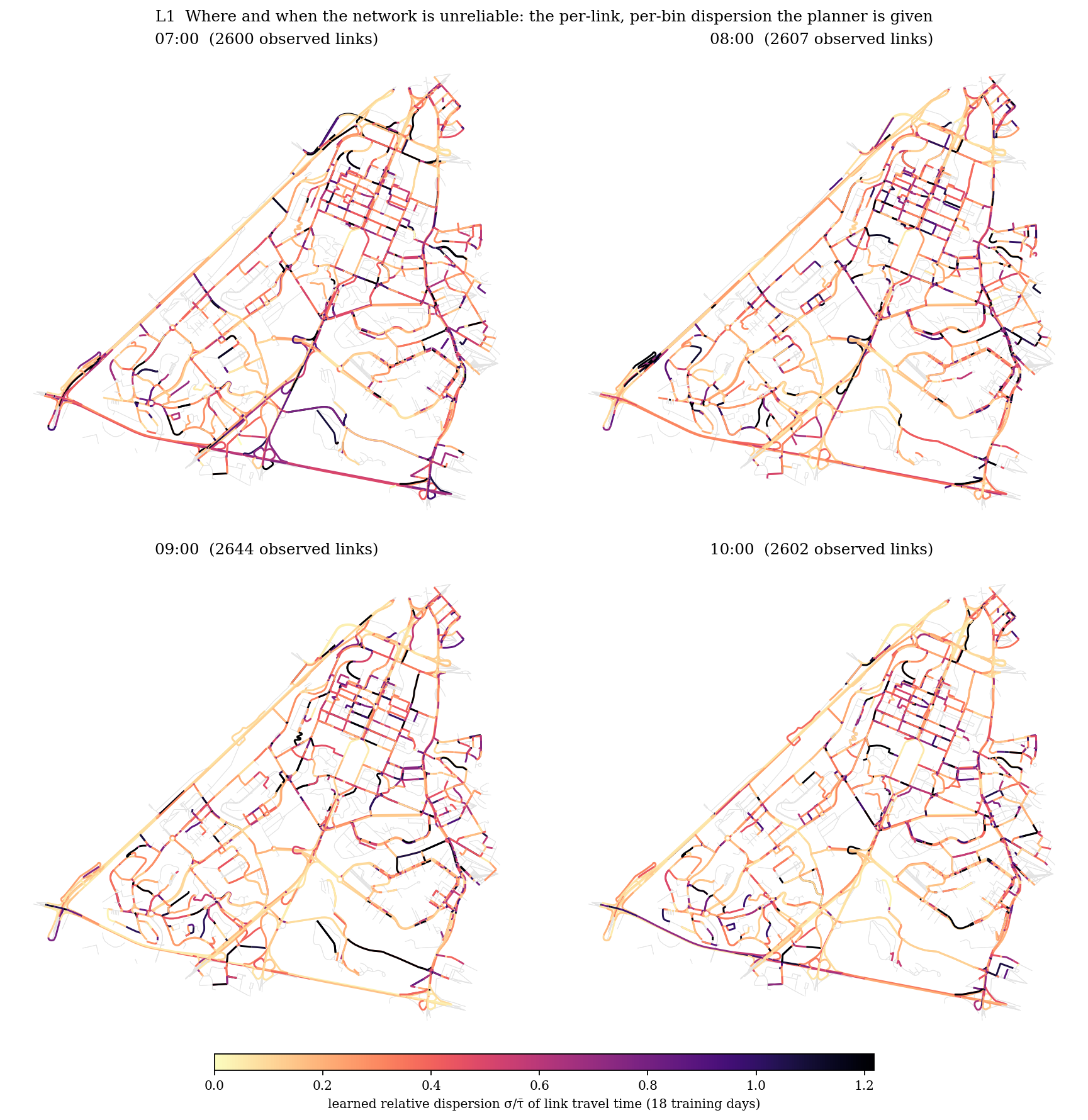}
\caption{Spatial and temporal variation
in relative travel-time dispersion
across the EUR road network at four
morning departure times.}
\label{fig:dispersion_network}
\end{figure}

We first examine whether historical
observations provide stable estimates
of travel-time variability beyond
expected time-dependent travel times.
For service arc $a$ and departure-time
bin $b$, relative dispersion is defined as
\begin{equation}
s_a(b)=
\frac{\widehat\sigma_a(b)}
{\bar\tau_a(b)},
\label{eq:relative_dispersion}
\end{equation}
where $\bar\tau_a(b)$ and
$\widehat\sigma_a(b)$ are estimated
from the 18 training days. Expected travel times exhibit high
stability between training and held-out
periods, with an arc-level correlation
rounding to 1.000. Travel-time dispersion
is also persistent, with training-to-test
correlations of 0.83 for service arcs
and 0.92 for individual road links.
Nevertheless, its magnitude varies
substantially across the network:
the 90th percentile of relative
dispersion is approximately twice
the 10th percentile. Figure~
\ref{fig:dispersion_network}
illustrates this spatial and temporal
heterogeneity.

A supplementary link-grouped prediction
analysis shows that historical link
dispersion explains 80.5\% of the
variation in test-period dispersion
($R^2=0.805$). Incorporating neighboring
links, road characteristics, and
additional traffic descriptors increases
this value only to 0.818. The limited
improvement suggests that direct
historical estimates capture much
of the persistent variation without
requiring a more complex predictive
model. These findings support the use of
historically estimated dispersion
in route evaluation. They also
indicate that a uniform uncertainty
level may obscure meaningful differences
between routing alternatives. However,
individual arc variability alone cannot
characterize uncertainty accumulated
along a route when travel-time
fluctuations are dependent. The corresponding variants are denoted
L-Depart-scen for common-factor scenarios,
L-Depart-SAA for historical-day scenarios,
L-Depart-SAA-shuf for independently shuffled
historical-day scenarios, and L-Depart-ops
for the risk-guided destroy operator.

\subsection{Cross-Arc Dependence and
Accumulated Route Uncertainty}
\label{sec:route_covariance}

We next examine the contribution of
cross-arc dependence to accumulated
travel-time uncertainty. Relative
travel-time deviations exhibit a
mean pairwise correlation of
approximately 0.40 across the
diagnostic instances, indicating
that delays on different arcs
frequently occur together.

For a sequence of $k$ arcs, the
variance of accumulated travel time is

\begin{equation}
\operatorname{Var}
\left(\sum_{a=1}^{k}T_a\right)
=
\sum_{a=1}^{k}\sigma_a^2
+
2\sum_{a<b}
\operatorname{Cov}(T_a,T_b).
\label{eq:route_variance}
\end{equation}

Hence, ignoring positive covariances
underestimates the uncertainty
accumulated along successive arcs.

\begin{figure}[h!]
\centering
\includegraphics[width=0.82\linewidth]
{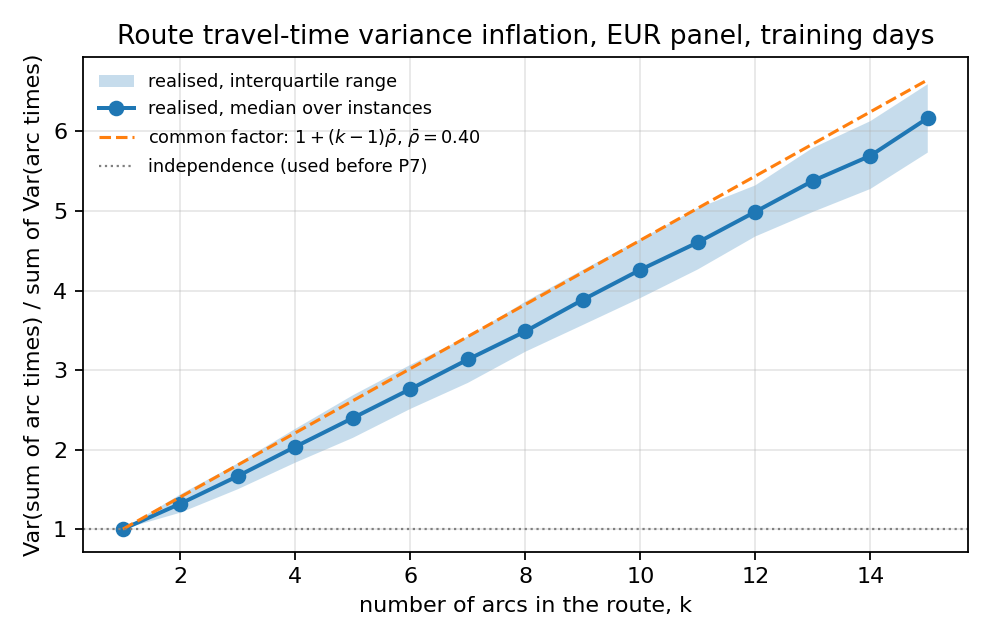}
\caption{Inflation of accumulated
travel-time variance relative to
the independence assumption.
The solid line and shaded region
show the empirical median and
interquartile range across six
diagnostic instances; the dashed
line represents the common-correlation
approximation with
$\widehat\rho=0.40$.}
\label{fig:variance_inflation}
\end{figure}

Figure~\ref{fig:variance_inflation}
compares empirical accumulated variance
with the variance obtained under
independent arc travel times.
Across six diagnostic instances,
the median variance-inflation factor
increases from 2.40 for five arcs
to 4.26 for ten arcs and 6.17
for 15 arcs. Thus, the effect of
cross-arc dependence becomes more
pronounced as additional arcs
are traversed.

The common-correlation approximation
in Eq.~\eqref{eq:risk_variance}
provides a parsimonious representation
of this effect. With
$\widehat\rho=0.40$, it yields
variance-inflation factors of
2.6, 4.6, and 6.6 for five,
ten, and 15 equally dispersed
arcs, respectively, broadly
following the empirical pattern. These results demonstrate the
importance of cross-arc dependence
for representing accumulated
travel-time uncertainty. Whether
this additional information also
improves realized routing
performance is examined separately
in Section~\ref{sec:computational_results}.

\subsection{Same-Day Predictability and
Departure-Time Decisions}
\label{sec:sameday_value}

Historical estimates describe recurring
traffic patterns, but observations
available before departure may provide
additional information about the
operating day. We examine whether
such observations improve departure-time
decisions using six medium-sized
instances and seven held-out days. Morning traffic observations available
before 07:00 explain 48.0\% of
subsequent travel-time variation
when using arc-specific information,
compared with 63.7\% using a
network-wide day factor. These results
indicate that early observations
contain predictive information
about subsequent traffic conditions.

To assess its operational value,
we update the risk-aware departure
policy using the estimated day factor.
An oracle-factor benchmark uses the
realized whole-day factor to distinguish
limitations of traffic prediction
from those of departure-time
flexibility. Despite the available
information, departure times change
in only two of the 42 instance--day
evaluations, and the average reduction
in penalized operational loss is
approximately 0.03. The improvement
remains limited when the departure-time
grid is refined from 30 to 10 minutes.

\begin{figure}[htbp]
\centering
\includegraphics[width=0.85\linewidth]
{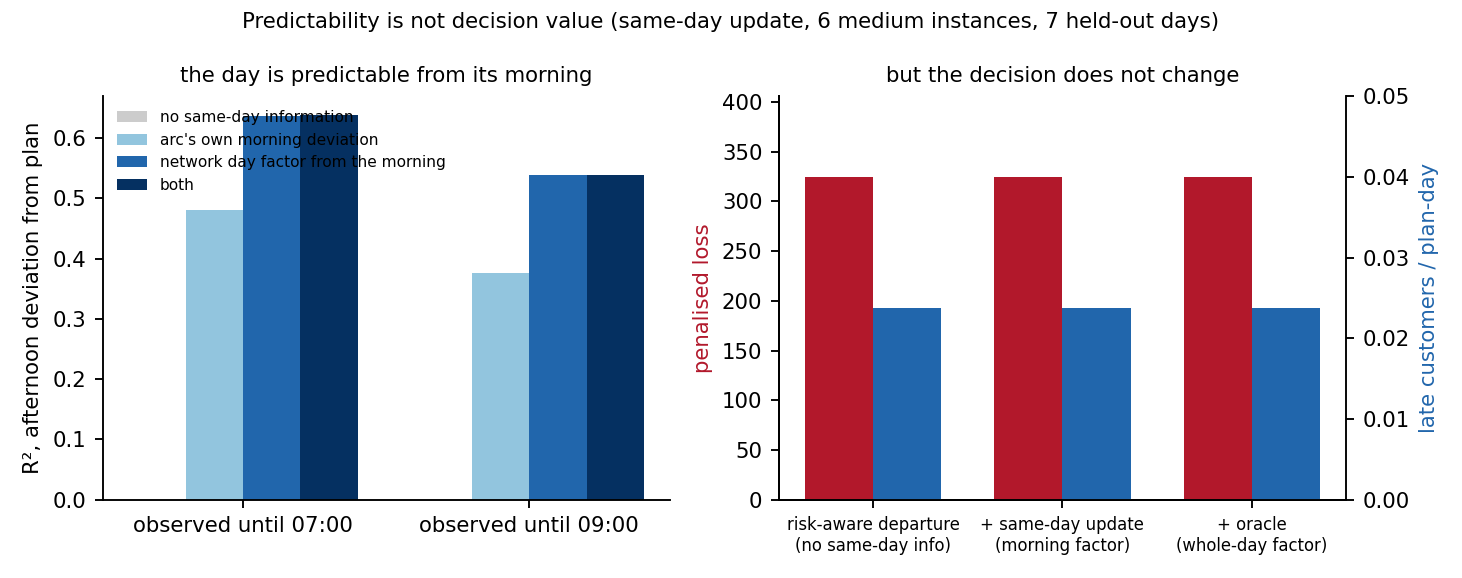}
\caption{Same-day traffic predictability
and its operational value for
departure-time decisions.
The left panel reports predictive
performance using morning traffic
observations; the right panel compares
operational outcomes under historical
information, morning updates, and
the realized whole-day factor.}
\label{fig:sameday_value}
\end{figure}

The results indicate that predictive
information does not necessarily
produce corresponding improvements
in routing decisions. In these
instances, the selected departure
times are largely insensitive to
updates in the network-wide traffic
factor. This finding is specific
to departure-time adjustment and
does not establish the value of
additional information for other
decision dimensions. In particular, early traffic
observations may influence the
selection of physical road-network
paths even when departure times
remain unchanged. This distinction
motivates the subsequent comparison
of static and information-adaptive
path-selection policies.

\section{Computational Results}
\label{sec:computational_results}

We first assess the operational value of
incorporating estimated traffic variability
and dependence into routing decisions.
We then examine which traffic representations
are most valuable, how their benefits change
with physical path flexibility and information
availability, and the resulting implications
for operating cost, reliability, and
computational performance.

\subsection{Operational Value of Traffic Learning}
\label{sec:learning_departure_value}

We begin by examining whether incorporating
estimated travel-time variability and
dependence improves realized routing
performance, and how this benefit interacts
with departure-time flexibility.
Table~\ref{tab:factorial_value} reports
the factorial comparisons across the
720 benchmark instances. Optimizing
departure times using mean travel times
alone reduces penalized operational loss
by 5.4\%, whereas incorporating traffic
variability and dependence with fixed
departures reduces it by only 0.7\%.
When departure times are optimized,
however, incorporating these estimates
reduces infeasible-route rates by 78.9\%
and late customer visits by 86.1\%,
at a 1.1\% increase in operating cost.
The resulting reduction in penalized
loss is 4.7\%. Relative to the
deterministic fixed-departure baseline,
the combined policy reduces loss
by 9.9\% and operating cost by 2.8\%.

\begin{table}[htbp]
\centering
\caption{Effects of traffic learning and
departure-time flexibility across the
720-instance factorial experiment.}
\label{tab:factorial_value}
\small
\begin{tabular}{lrrrr}
\toprule
Comparison
& Cost & Infeasible & Late & Loss \\
& (\%) & (\%) & (\%) & (\%) \\
\midrule
D-Depart vs.\ D-Fixed
& $-3.9$ & $-20.6$ & $-28.7$ & $-5.4$ \\
L-Fixed vs.\ D-Fixed
& $+0.7$ & $-14.2$ & $-11.0$ & $-0.7$ \\
L-Depart vs.\ D-Depart
& $+1.1$ & $-78.9$ & $-86.1$ & $-4.7$ \\
L-Depart vs.\ D-Fixed
& $-2.8$ & $-83.2$ & $-90.1$ & $-9.9$ \\
\bottomrule
\end{tabular}

\smallskip
\parbox{0.96\linewidth}{\footnotesize
\textit{Note.} Infeasible denotes the
infeasible-route rate; Late denotes late
customers per plan-day; Loss denotes
penalized operational loss. All contrasts
are significant at the 1\% level after
Holm correction.}
\end{table}

The factorial analysis confirms that
these effects are not simply additive.
The interaction between traffic learning
and departure-time flexibility is
$-14.92$ for penalized loss,
$-0.058$ for infeasible-route rate,
and $-0.172$ for late customer visits
(all $p<0.0001$). Thus, the benefit
of incorporating travel-time variability
and dependence is substantially greater
when the optimizer can adjust departures.
The magnitude of this benefit also depends
on operational constraints, particularly
customer time-window pressure.

\begin{figure}[htbp]
\centering
\includegraphics[width=\linewidth]
{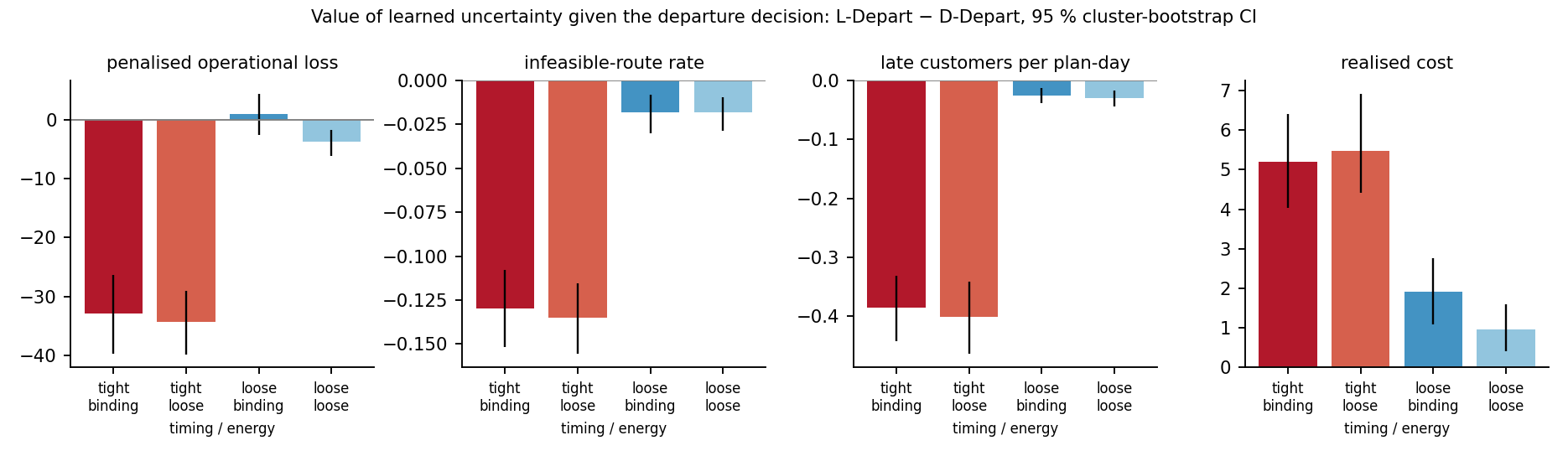}
\caption{Effect of uncertainty-aware
planning relative to deterministic
departure optimization across
time-window and battery regimes.
Bars show paired mean differences
(L-Depart minus D-Depart), with
95\% instance-cluster bootstrap
confidence intervals. Each regime
contains 180 instances with
7--14 customers.}
\label{fig:learning_by_regime}
\end{figure}

Figure~\ref{fig:learning_by_regime}
shows that, under tight time windows,
L-Depart reduces penalized loss by
7.6\% and 9.2\% with binding and loose
battery constraints, respectively.
Late visits decrease by 85--88\%
and infeasible-route rates by 75--87\%,
with operating cost increasing by
approximately 1.6--1.7\%.
Under loose time windows, the loss
improvements are much smaller, and
no significant reduction is detected
when battery constraints are binding.
The interaction analysis similarly
identifies time-window pressure as
the stronger moderator of learning
benefits: its additional interaction
effect is significant for loss,
late visits, and route infeasibility
(all $p<0.0001$), whereas the
corresponding effects of binding
battery constraints are smaller
or not statistically significant.

\begin{figure}[htbp]
\centering
\includegraphics[width=\linewidth]
{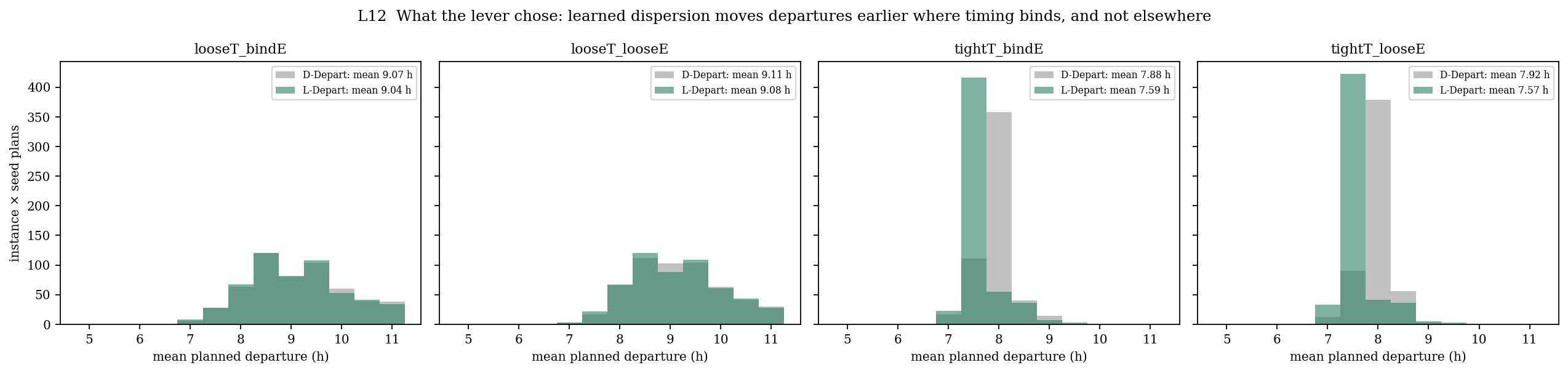}
\caption{Distributions of mean planned
departure times under deterministic
(D-Depart, gray) and uncertainty-aware
(L-Depart, green) optimization across
four combinations of time-window and
battery constraints. Each observation
represents the mean departure time
across routes in a planned solution.
Both policies use the same admissible
departure-time grid.}
\label{fig:departure_response}
\end{figure}

The departure-time decisions help
explain this pattern.
Figure~\ref{fig:departure_response}
compares the departures selected by
D-Depart and L-Depart across the four
operational regimes. Under tight
time windows, incorporating traffic
variability and dependence shifts
planned departures approximately
17--21 minutes earlier. Under loose
time windows, the corresponding
shifts are only about two minutes.
Earlier departures provide additional
time to absorb travel-time deviations
before customer deadlines, while
changes in customer sequences and
recharging decisions may also
contribute to the observed reliability
improvements. The effect of traffic
learning therefore depends not only
on the information available but also
on the constraints and decisions
through which the optimizer can
respond to that information.

\begin{figure}[htbp]
\centering
\includegraphics[width=\linewidth]
{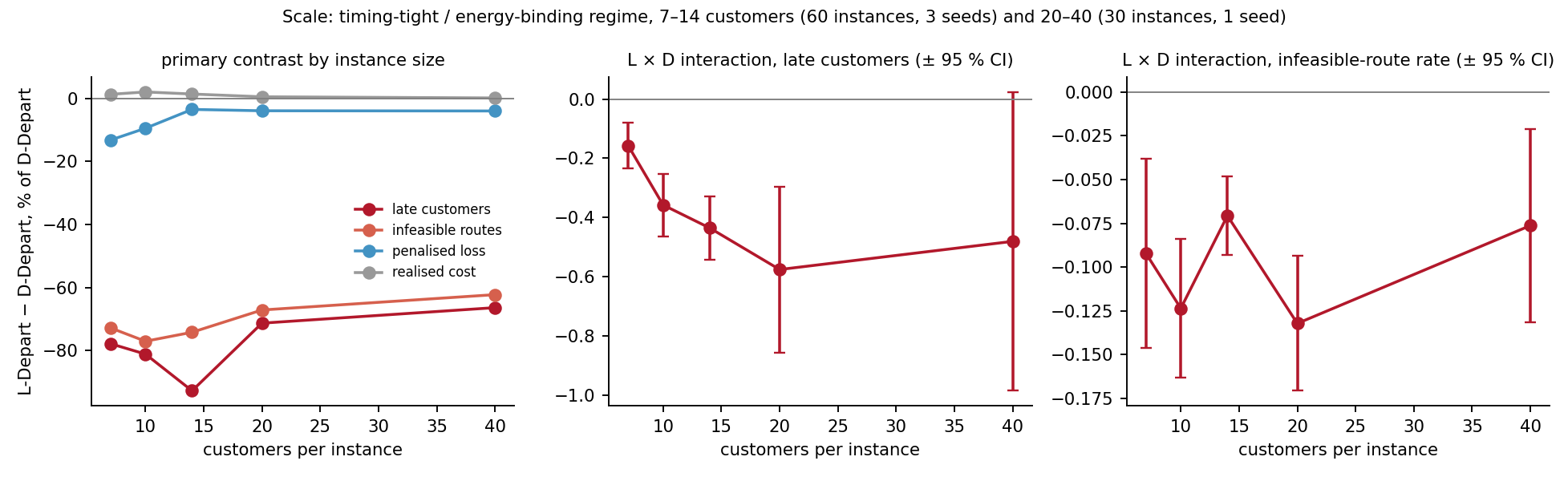}
\caption{Value of traffic learning under tight time windows and binding battery constraints. Left: relative changes from D-Depart to L-Depart. Other panels: learning--departure interactions for late customers and infeasible routes (95\% CIs). Results use 60 instances and three seeds for 7--14 customers, and 30 instances and one seed for 20--40 customers.}
\label{fig:scale_learning_interaction}
\end{figure}

The benefits also persist as problem
size increases.
Figure~\ref{fig:scale_learning_interaction}
extends the comparison to instances
with 7--40 customers under tight
time windows and binding battery
constraints. At 20 and 40 customers,
L-Depart reduces late visits by
71\% and 66\%, respectively, and
infeasible-route rates by 67\%
and 62\%, relative to D-Depart.
Penalized loss decreases by 3.9\%
and 4.0\%, although these latter
differences narrowly miss significance
after Holm correction ($p=0.052$
and $p=0.058$). Operating cost
differences remain small and are
not statistically significant.
These results indicate that the
reliability benefits extend to
larger tested instances, while
the evidence for additional loss
reductions is less conclusive.

\subsection{Value of Traffic Information and Representation Detail}
\label{sec:information_value}
\label{sec:uncertainty_ladder}

Having established the operational benefits of
traffic learning, we examine how much information
is needed to obtain them. We first distinguish
the value of a network-wide uncertainty level
from that of arc-specific dispersion, before
assessing whether richer scenario representations
provide additional improvements.

Across the 720 benchmark instances, L-Depart-flat,
which replaces arc-specific dispersion with a
common network-wide relative dispersion level,
reduces penalized loss by 4.0\%, infeasible-route
rates by 67.5\%, and late customer visits by
69.8\% relative to D-Depart. This accounts for
approximately 85\% of the loss reduction achieved
by L-Depart. Retaining arc-specific dispersion
provides a further 0.75\% reduction in penalized
loss ($p<0.0001$, Holm-adjusted), together with
35\% fewer remaining infeasible routes and
54\% fewer remaining late visits, without a
significant change in operating cost.

\begin{figure}[htbp]
\centering
\includegraphics[width=0.92\linewidth]
{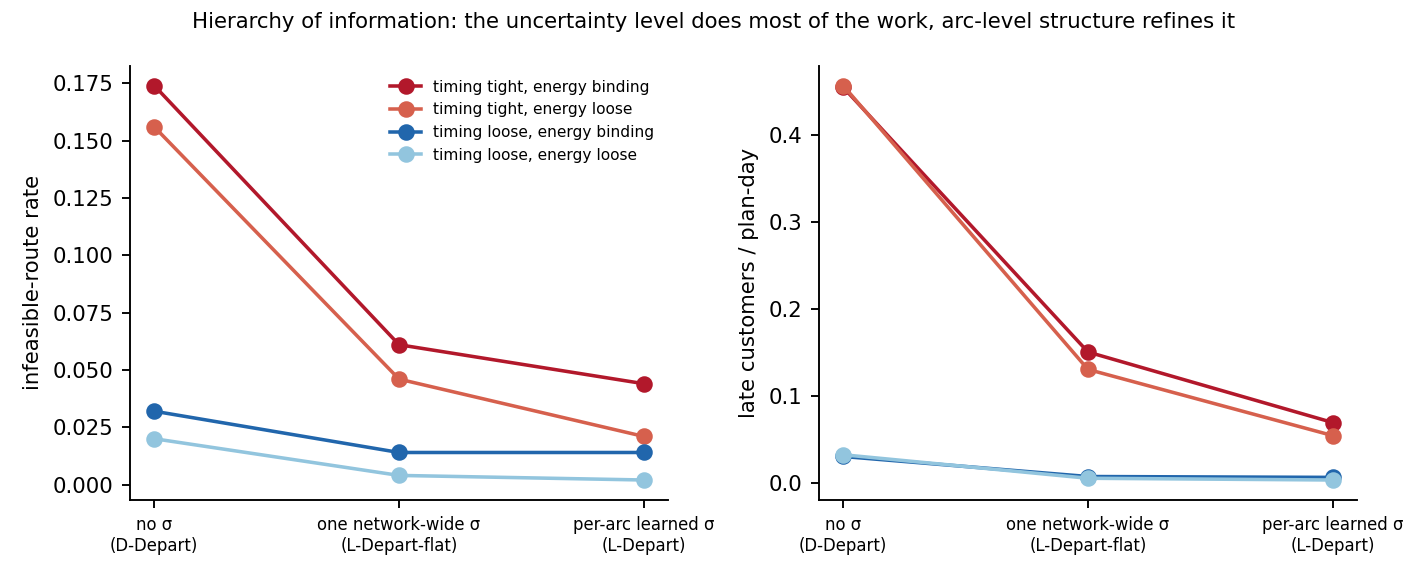}
\caption{Incremental value of traffic uncertainty
information across operational regimes.
The figure compares departure optimization
without uncertainty information, with
network-wide relative dispersion, and
with arc-specific learned dispersion.}
\label{fig:level_vs_structure}
\end{figure}

Figure~\ref{fig:level_vs_structure} shows that
the incremental benefit of arc-specific
information is concentrated under tight time
windows. The importance of the overall
uncertainty level also persists at larger
scales: for 20- and 40-customer instances,
L-Depart-flat reduces late visits by 61\%
and 69\%, respectively, and infeasible-route
rates by 54\% and 63\%. The additional effects
of arc-specific dispersion are not statistically
detectable at these sizes, although the larger
instances involve fewer observations and one
search seed. The congestion-based Legacy policy,
by contrast, does not significantly improve
penalized loss or lateness relative to D-Fixed
(both adjusted $p=0.87$).

We next examine whether more detailed uncertainty
representations improve decisions beyond the
learned moments. Table~\ref{tab:uncertainty_ladder}
compares six uncertainty-aware variants on
120 instances with 10 or 14 customers, tight
time windows, and binding battery constraints.
The comparison includes learned moments,
common-factor scenarios, historical-day
sample-average approximation (SAA), and SAA
with independently shuffled arc-day assignments.
A separate variant introduces risk-guided
neighborhood construction. All variants retain
the same departure-time flexibility, ALNS
budget, and held-out evaluation conditions.

\begin{table}[htbp]
\centering
\caption{Effects of alternative uncertainty
representations on 120 instances with tight
time windows and binding battery constraints.
Changes are relative to D-Depart.}
\label{tab:uncertainty_ladder}
\small
\begin{tabular}{lrrrr}
\toprule
Policy
& Cost (\%)
& Infeasible (\%)
& Late (\%)
& Loss (\%) \\
\midrule
L-Depart-flat
& $+1.2$ & $-58.0$ & $-63.9$ & $-4.8$ \\
L-Depart (moments)
& $+1.6$ & $-75.9$ & $-86.8$ & $-5.9$ \\
L-Depart-ops
& $+1.5$ & $-75.8$ & $-87.6$ & $-6.1$ \\
L-Depart-scen
& $+1.6$ & $-72.0$ & $-73.6$ & $-5.7$ \\
L-Depart-SAA
& $+1.9$ & $-87.7$ & $-87.7$ & $-6.8$ \\
L-Depart-SAA-shuf
& $+1.8$ & $-87.1$ & $-88.8$ & $-6.7$ \\
\bottomrule
\end{tabular}

\smallskip
\parbox{0.96\linewidth}{\footnotesize
\textit{Note.} Infeasible denotes infeasible-route
rate; Late denotes late customers per plan-day.
The comparison uses 60 instances per class,
three ALNS seeds, and seven held-out days.
L-Depart-scen uses learned common-factor
scenarios; SAA uses complete historical-day
scenarios; SAA-shuf independently permutes
historical days by arc; and L-Depart-ops
adds a risk-guided destroy operator.}
\end{table}

Historical-day SAA reduces infeasible-route
rates by 87.7\% relative to D-Depart,
compared with 75.9\% under the moment-based
evaluator. This represents a further
48.9\% reduction in the remaining
infeasible-route rate ($p=0.0002$,
Holm-adjusted). However, the additional
reduction in penalized loss (0.95\%)
is not statistically significant after
Holm correction, nor are the differences
in operating cost and late visits.
Thus, historical scenarios provide a
selective route-feasibility improvement
rather than a consistent advantage
across all performance measures.
Moreover, the moment-based and SAA
evaluators differ in the failure events
represented by their planning scores,
as explained in
Section~\ref{subsec:risk_evaluation};
the comparison therefore does not isolate
the effect of uncertainty representation alone.

Preserving the observed alignment of
traffic conditions across arcs provides
no detectable additional benefit:
historical SAA and shuffled SAA do not
differ significantly in any reported
outcome (all adjusted $p\geq0.47$).
The shuffled scenarios retain each
arc's marginal historical variation
and within-day profile but disrupt
cross-arc day synchronization.
The common-factor scenario model also
offers no significant improvement in
penalized loss or route feasibility
over learned moments, while producing
99\% more late visits ($p=0.001$,
Holm-adjusted). Similarly, introducing
a risk-guided destroy operator yields
no statistically detectable improvement
over the standard moment-based ALNS.

\subsection{Physical Path Flexibility and Information Timing}
\label{subsec:results_path_choice}
\label{subsec:results_path_recourse}

We next examine where traffic information creates
value when alternative physical road paths are
available. The analysis distinguishes the benefit
of selecting historically preferable paths from
that of optimizing path choices within complete
vehicle routes, and assesses whether same-day
observations provide additional decision value.
We first hold the pre-dispatch plan fixed
(Mode C), before allowing routing, recharging,
and departure decisions to be reoptimized
in anticipation of physical path choices
(Mode P).

Table~\ref{tab:results_path_choice} compares
the original free-flow paths (A0), paths
selected independently for each service arc
using historical mean costs (A0-TrainMean),
and route-aware selection using historical
means (A1-Mean) or training-day scenarios
(A1-SAA).

\begin{table*}[t]
\centering
\small
\caption{Effect of physical path selection on
held-out operational performance.}
\label{tab:results_path_choice}
\begin{tabular}{lrrr}
\toprule
Comparison
& Cost (\%)
& Infeasible (\%)
& Loss (\%) \\
\midrule
\multicolumn{4}{l}{\textit{Mode C: fixed pre-dispatch
plan (720 instances, $K=3$)}}\\
A0-TrainMean vs.\ A0
& $-4.0$ & $+224$ & $+2.3$\\
A1-Mean vs.\ A0
& $-4.8$ & $-14$ & $-4.6$\\
A1-SAA vs.\ A0-TrainMean
& $-0.7$ & $-77$ & $-7.0$\\
A1-SAA vs.\ A0
& $-4.7$ & $-24$ & $-4.8$\\
\midrule
\multicolumn{4}{l}{\textit{Mode P: reoptimized
pre-dispatch plan (60 instances, $K=3$)}}\\
A0M-SAA-P vs.\ A0-SAA-P
& $-4.5$ & $+24$ & $-3.8$\\
A1-SAA-P vs.\ A0M-SAA-P
& $-0.9$ & $-7.7$ & $-1.9$\\
A1-SAA-P vs.\ A0-SAA-P
& $-5.4$ & $+14$ & $-5.6$\\
\bottomrule
\end{tabular}

\medskip
\parbox{0.92\textwidth}{\footnotesize
\textit{Note.} Changes are relative to the
second policy in each comparison; negative
values indicate improvements. Infeasible
denotes infeasible-route rate. All loss
contrasts are significant after Holm
correction, whereas Mode P infeasibility
differences are not significant.
Mode P uses medium-sized instances
with tight time windows and binding
battery constraints. All comparisons
use seven held-out traffic days.}
\end{table*}

With the pre-dispatch plan fixed, selecting
paths independently according to historical
mean costs reduces operating cost by 4.0\%
but increases the infeasible-route rate
from 0.020 to 0.066, resulting in 2.3\%
higher penalized loss. This deterioration
is concentrated in energy-binding instances,
where locally preferable paths can increase
energy requirements without accounting for
downstream battery constraints. In contrast,
route-aware SAA selection reduces loss by
7.0\% relative to independently selected
historical-mean paths and by 4.8\% relative
to the original free-flow paths (95\% CI:
4.4--5.2\% reduction). Route-aware
mean-based selection achieves a comparable
4.6\% reduction. The principal benefit
therefore comes from evaluating physical
path choices within complete vehicle routes,
rather than improving individual service
arcs in isolation.

When the pre-dispatch plan is reoptimized
(Mode P), historical-mean fixed paths
reduce loss by 3.8\% relative to the
free-flow reference, as routing and
departure decisions can adapt to the
changed paths. Route-aware static selection
provides a further 1.9\% reduction,
yielding an overall loss improvement of
5.6\%. The corresponding infeasibility
differences are not statistically
significant. Together, these comparisons
show that coordinating physical path
choices with routing decisions is
important, while much of the benefit
can already be obtained using historical
mean information.

We then examine whether traffic observations
available before departure improve physical
path selection beyond route-aware static
planning. Table~\ref{tab:results_path_recourse}
compares historical-day SAA with path
selection conditioned on a 07:00 traffic
signal (B-Signal) and a retrospective
perfect-information benchmark (B-Oracle).
The earlier 04:45 signal is also examined.
Mode P additionally allows the first-stage
plan to anticipate signal-informed recourse.

\begin{table*}[t]
\centering
\small
\caption{Incremental value of signal-informed
and perfect-information physical path
selection.}
\label{tab:results_path_recourse}
\begin{tabular}{lrrr}
\toprule
Comparison
& Cost (\%)
& Infeasible (\%)
& Loss (\%) \\
\midrule
\multicolumn{4}{l}{\textit{Mode C: fixed
pre-dispatch plan (720 instances, $K=3$)}}\\
B-Signal vs.\ A1-SAA
& $-0.26$ & $+2.8$ & $-0.20$\\
B-Oracle vs.\ A1-SAA
& $-1.07$ & $-21.0$ & $-1.32$\\
B-Signal (04:45) vs.\ A1-SAA
& $+0.20$ & $+7.0$ & $+0.31$\\
\midrule
\multicolumn{4}{l}{\textit{Mode P: reoptimized
pre-dispatch plan (60 instances, $K=3$)}}\\
B-Signal-P vs.\ A1-SAA-P
& $-0.33$ & $+12.5$ & $-0.02$\\
B-Oracle-P vs.\ A1-SAA-P
& $-1.08$ & $-25.0$ & $-2.02$\\
\bottomrule
\end{tabular}

\medskip
\parbox{0.92\textwidth}{\footnotesize
\textit{Note.} Changes are relative to
the second policy in each comparison.
All Mode C loss differences are
significant after Holm correction.
In Mode P, the signal-policy loss
difference is not significant, whereas
the oracle improvement is significant.
Mode P infeasibility differences are
not significant. All comparisons use
seven held-out traffic days; Mode P
covers medium-sized instances with
tight time windows and binding battery
constraints.}
\end{table*}

With the pre-dispatch plan fixed, the
07:00 signal reduces penalized loss by
only 0.20\% relative to static SAA path
selection (95\% CI: 0.08--0.29\%
reduction), without a detectable
improvement in route feasibility.
The perfect-information benchmark
achieves a 1.32\% loss reduction
relative to static selection,
indicating limited remaining potential
within the tested candidate paths.
Despite the strong predictive accuracy
of the 07:00 signal (training
leave-one-out $R^2=0.87$), its
operational contribution is modest.
The earlier 04:45 signal is less
predictive ($R^2=0.08$) and increases
realized loss by 0.31\%. Anticipating signal-informed path
selection during first-stage optimization
does not materially change this result.
In Mode P, the signal policy reduces
penalized loss by only 0.02\%
($p=0.95$) relative to static
path-aware planning, whereas the
perfect-information benchmark achieves
a 2.02\% reduction. The interaction
between historical scenario information
and signal-based adaptation is also
not statistically significant for
penalized loss ($p=0.052$).

\subsection{Cost-Reliability Trade-off and Robustness}
\label{sec:reliability_cost}
\label{sec:robustness}

\begin{figure}[h!]
\centering
\includegraphics[width=0.95\linewidth]
{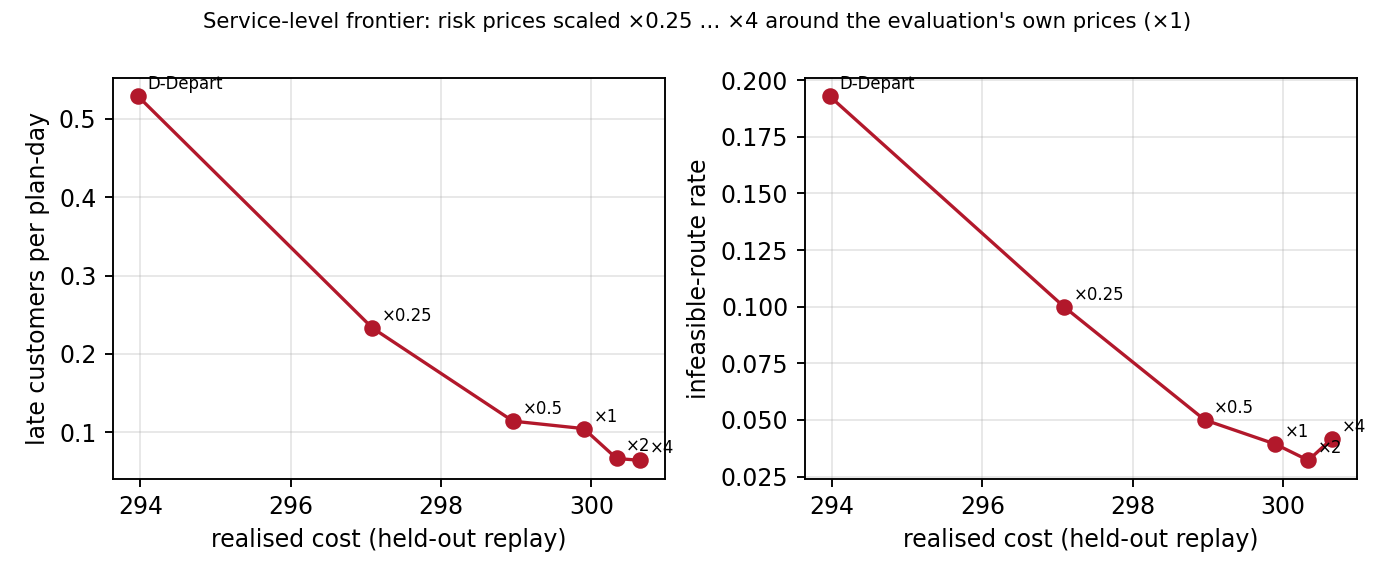}
\caption{Realized operating cost versus
late customer visits (left) and infeasible-route
rate (right) under alternative risk-penalty
settings. All solutions are evaluated using
the same operational-loss coefficients.}
\label{fig:service_level_frontier}
\end{figure}

The preceding results show that accounting for
travel-time uncertainty can substantially improve
service reliability. We now examine the operating
cost of these improvements and their robustness
to changes in risk preferences, traffic conditions,
and planning assumptions. Figure~\ref{fig:service_level_frontier} shows
that substantial reliability gains can be
achieved at a relatively small operating-cost
premium. Across 60 medium-sized instances with
tight time windows and binding battery constraints,
we vary the planning penalties for lateness and
route infeasibility by a common multiplier
$\lambda\in\{0.25,0.5,1,2,4\}$, while keeping
the evaluation penalties unchanged.
At the reference setting ($\lambda=1$),
L-Depart reduces late visits and infeasible-route
rates by approximately 80\%, with operating
cost increasing by only 2\% relative to
D-Depart. Increasing risk penalties further
provides diminishing returns: penalized loss
is lowest at $\lambda=2$, whereas the
highest penalty setting does not yield
additional reliability improvements.
Thus, accounting for traffic uncertainty
offers substantial service benefits without
a proportional increase in operating cost.

\begin{figure}[h!]
\centering
\includegraphics[width=\linewidth]
{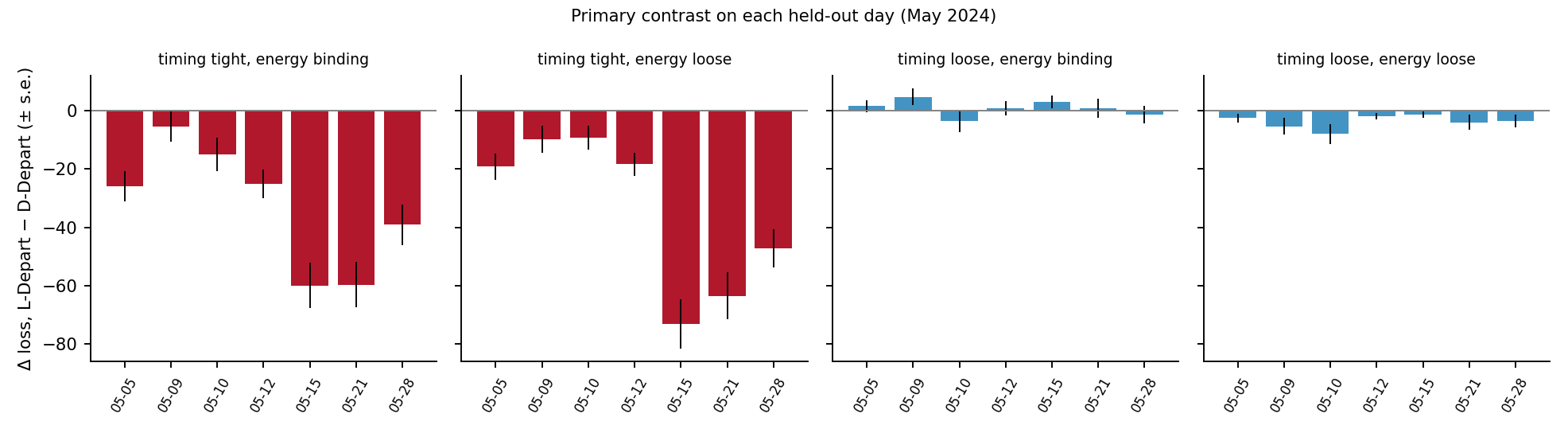}
\caption{Difference in penalized operational
loss (L-Depart minus D-Depart) across seven
held-out traffic days and four operational
regimes. Bars represent mean differences
across 180 instances per regime, with
standard-error intervals. Negative values
favor L-Depart.}
\label{fig:heldout_robustness}
\end{figure}

The reliability benefits also persist across
held-out traffic realizations.
Figure~\ref{fig:heldout_robustness} shows that
L-Depart reduces penalized loss on all seven
test days under tight time windows, regardless
of battery constraints. Under loose time
windows, the improvements are smaller and
occasionally reverse when battery constraints
are binding. This pattern is consistent with
the operational-regime analysis in
Section~\ref{sec:learning_departure_value}:
learning is most valuable when limited timing
flexibility makes travel-time deviations
consequential.

The results are similarly stable under
moderate misspecification of traffic
uncertainty. Scaling the estimated
travel-time standard deviations by
0.75--1.50 and varying the common
correlation parameter by $\pm0.20$
produces comparable improvements in
penalized loss and service reliability.
Refining the departure-time grid from
30 to 10 minutes also leaves the main
comparison essentially unchanged,
although it slightly improves the
performance of L-Depart itself.
These findings indicate that the
observed benefits are not critically
dependent on the precise uncertainty
estimates or departure-time resolution
used in planning. Finally, a leave-one-training-day-out
analysis examines the stability of
the historical-SAA results reported
in Section~\ref{sec:uncertainty_ladder}.
Removing each of the 18 training days
in turn preserves the direction of
SAA's route-feasibility improvement
over the moment-based evaluator.
However, the additional reduction in
penalized loss remains statistically
insignificant across these comparisons.

\subsection{Computational Performance}
\label{sec:computational_performance}

We assess the computational overhead of
uncertainty-aware planning by comparing
L-Depart and D-Depart across all five
instance sizes under the same ALNS
iteration budget. Table~\ref{tab:computational_runtime}
shows that incorporating estimated
travel-time variability and dependence
increases planning time, although the
relative overhead decreases with problem
size. At 40 customers, the additional
time is 3.66 seconds per plan (16\%).
The use of arc-specific rather than
network-wide dispersion adds little
further computational effort.
Thus, uncertainty-aware evaluation
introduces a moderate computational
overhead within the tested instance
sizes and search budgets.

\begin{table}[htbp]
\centering
\caption{Mean planning time across
instance sizes (800 ALNS iterations).}
\label{tab:computational_runtime}
\small
\begin{tabular}{rrrr}
\toprule
Customers & D-Depart (s) & L-Depart (s)
& Increase (\%) \\
\midrule
7  & 0.67  & 1.04  & 55 \\
10 & 1.33  & 2.08  & 56 \\
14 & 2.60  & 4.13  & 59 \\
20 & 12.55 & 16.74 & 33 \\
40 & 23.02 & 26.68 & 16 \\
\bottomrule
\end{tabular}

\smallskip
\parbox{0.95\linewidth}{\footnotesize
\textit{Note.} Results for 7--14 customers span four operational regimes (60 instances per class, three seeds); those for 20 and 40 customers cover tight time windows and binding battery constraints (30 instances per class, one seed). Times exclude held-out traffic replay and separate reoptimization experiments.}
\end{table}

Solution quality is additionally assessed
against set-partitioning references on
ten small deterministic instances.
Complete route enumeration certifies
optimal solutions for five instances,
while the remaining references are
restricted to enumerated route pools.
The deterministic ALNS achieves a mean
deviation of 0.04\% from these references.
This provides a limited validation of
the search procedure, rather than an
optimality guarantee for the uncertainty-aware
model or larger instances.

\section{Managerial Implications}
\label{sec:managerial_implications}

The findings suggest that logistics operators
should treat departure times as an integral
part of routing and recharging decisions,
rather than as fixed scheduling inputs.
Incorporating historical traffic uncertainty
into this joint planning process substantially
reduces service failures at a modest operating-cost
premium. The benefits are particularly pronounced
under tight delivery time windows, where limited
schedule flexibility makes unexpected delays
more consequential. Operators should therefore
prioritize uncertainty-aware planning for
time-critical deliveries, rather than applying
uniformly conservative schedules across all
operations.

Implementing such planning does not necessarily
require sophisticated traffic prediction systems.
A network-wide estimate of historical travel-time
variability captures most of the observed
reliability benefits, while arc-specific
information provides smaller additional gains.
This supports a gradual implementation strategy:
operators can first incorporate basic traffic
uncertainty into existing routing systems and
introduce more detailed estimates where service
requirements justify the additional complexity.

A further implication concerns the coordination
of physical road paths with vehicle routing.
Selecting individually cheaper paths between
consecutive stops can increase route infeasibility,
particularly under restrictive battery conditions.
Path choices should instead account for their
consequences for the complete route, including
downstream arrival times and charging requirements.
Moreover, the limited additional benefits of
same-day traffic signals in the tested setting
suggest that investments in more timely traffic
information should be evaluated by their
incremental operational value, rather than
predictive accuracy alone. Moreover, operators should calibrate their
planning preferences to the economic consequences
of late deliveries and route failures. The
cost--reliability analysis indicates that
substantial service improvements can be achieved
with relatively small cost increases, while
stronger risk penalties eventually yield
diminishing returns. The practical objective
is therefore not to eliminate uncertainty,
but to identify the level of service reliability
that justifies its operational cost.


\section{Conclusions}
\label{sec:con}

This paper investigated which characteristics of
urban traffic are worth learning for time-dependent
electric vehicle routing and recharging, and how
their operational value depends on the decisions
available to the optimizer. Using historical
floating-car data, we developed a risk-aware
adaptive large neighborhood search that
incorporates travel-time variability and
cross-arc dependence into routing, recharging,
and departure-time optimization. We further
examined physical path flexibility and
information-adaptive recourse to distinguish
the value of historical traffic knowledge
from that of same-day observations. The empirical analysis showed that travel-time
dispersion is sufficiently stable to support
historical estimation, yet heterogeneous across
the network. Cross-arc dependence also contributes
substantially to accumulated route uncertainty.
Nevertheless, richer traffic representations do
not necessarily improve operational decisions.
A network-wide dispersion estimate captures
approximately 85\% of the penalized-loss
improvement achieved with arc-specific estimates,
while historical traffic-day scenarios provide
additional route-feasibility benefits without
consistent improvements across other outcomes.
These findings distinguish the predictability
of traffic uncertainty from its decision value.

The computational results demonstrate that the
value of learned uncertainty depends strongly
on departure-time flexibility and operational
constraints. Across 720 benchmark instances,
uncertainty-aware departure optimization reduces
infeasible-route rates by 78.9\% and late
customer visits by 86.1\% relative to
deterministic departure optimization, at a
1.1\% increase in operating cost and a
4.7\% reduction in penalized loss. The
factorial analysis confirms the complementary
effects of learning and departure flexibility,
particularly under tight customer time windows.
Reliability improvements persist in instances
with up to 40 customers, although loss
reductions at the two largest sizes are
less statistically conclusive.

The physical-path experiments further show
that better traffic information does not
necessarily yield better routing decisions.
Selecting historical-mean paths independently
can reduce travel cost while increasing route
infeasibility and penalized loss. In contrast,
route-aware path selection reduces penalized
loss by 4.8\% relative to the original
paths, with benefits also observed when
the pre-dispatch plan is reoptimized.
Historical mean information captures much
of this advantage, whereas same-day traffic
signals provide limited additional value.
Anticipating signal-informed recourse in
first-stage planning does not significantly
improve penalized loss. Together, these
findings demonstrate that the value of traffic
learning depends not only on information
quality, but also on how that information
enters routing decisions.

The cost-reliability analysis indicates that
substantial service improvements can be
achieved at modest operating-cost premiums,
with results remaining stable under the
tested parameter perturbations. Nevertheless,
the study is limited to one urban district
and month, with partially reconstructed
traffic observations and synthetic routing
instances rather than operational fleet data.
Cross-arc dependence is approximated through
a common correlation structure, while physical
path selection is restricted to finite
candidate sets without en-route adaptation.
Larger-instance and recourse-aware experiments
also use more limited samples. Future research
should assess transferability across cities,
seasons, and operating fleets, and investigate
dynamic reoptimization, localized traffic
disruptions, and more detailed charging-station
conditions.

\section*{Declaration of Generative AI and AI-Assisted
Technologies in the Writing Process}

During the preparation of this manuscript, the authors
used ChatGPT (OpenAI) solely for language checking,
grammatical revision, and improving the clarity of the
text. The authors reviewed and verified all AI-assisted
revisions and take full responsibility for the content
of the manuscript.

\bibliography{sample}

\begin{thebibliography}{41}
\expandafter\ifx\csname natexlab\endcsname\relax\def\natexlab#1{#1}\fi
\providecommand{\url}[1]{\texttt{#1}}
\providecommand{\href}[2]{#2}
\providecommand{\path}[1]{#1}
\providecommand{\DOIprefix}{doi:}
\providecommand{\ArXivprefix}{arXiv:}
\providecommand{\URLprefix}{URL: }
\providecommand{\Pubmedprefix}{pmid:}
\providecommand{\doi}[1]{\href{http://dx.doi.org/#1}{\path{#1}}}
\providecommand{\Pubmed}[1]{\href{pmid:#1}{\path{#1}}}
\providecommand{\bibinfo}[2]{#2}
\ifx\xfnm\relax \def\xfnm[#1]{\unskip,\space#1}\fi
\bibitem[{Avraham \& Raviv(2020)}]{avraham2020datadriven}
\bibinfo{author}{Avraham, E.}, \& \bibinfo{author}{Raviv, T.}
  (\bibinfo{year}{2020}).
\newblock \bibinfo{title}{The data-driven time-dependent traveling salesperson
  problem}.
\newblock {\it \bibinfo{journal}{Transportation Research Part B:
  Methodological}\/},  {\it \bibinfo{volume}{134}\/}, \bibinfo{pages}{25--40}.
  \DOIprefix\doi{10.1016/j.trb.2020.01.005}.
\bibitem[{Basso et~al.(2019)Basso, Kulcs{\'a}r, Egardt, Lindroth \&
  Sanchez-Diaz}]{basso2019energy}
\bibinfo{author}{Basso, R.}, \bibinfo{author}{Kulcs{\'a}r, B.},
  \bibinfo{author}{Egardt, B.}, \bibinfo{author}{Lindroth, P.}, \&
  \bibinfo{author}{Sanchez-Diaz, I.} (\bibinfo{year}{2019}).
\newblock \bibinfo{title}{Energy consumption estimation integrated into the
  electric vehicle routing problem}.
\newblock {\it \bibinfo{journal}{Transportation Research Part D: Transport and
  Environment}\/},  {\it \bibinfo{volume}{69}\/}, \bibinfo{pages}{141--167}.
  \DOIprefix\doi{10.1016/j.trd.2019.01.006}.
\bibitem[{Basso et~al.(2021)Basso, Kulcs{\'a}r \&
  Sanchez-Diaz}]{basso2021evrpml}
\bibinfo{author}{Basso, R.}, \bibinfo{author}{Kulcs{\'a}r, B.}, \&
  \bibinfo{author}{Sanchez-Diaz, I.} (\bibinfo{year}{2021}).
\newblock \bibinfo{title}{Electric vehicle routing problem with machine
  learning for energy prediction}.
\newblock {\it \bibinfo{journal}{Transportation Research Part B:
  Methodological}\/},  {\it \bibinfo{volume}{145}\/}, \bibinfo{pages}{24--55}.
  \DOIprefix\doi{10.1016/j.trb.2020.12.007}.
\bibitem[{Basso et~al.(2022)Basso, Kulcs{\'a}r, Sanchez-Diaz \&
  Qu}]{basso2022dsevrl}
\bibinfo{author}{Basso, R.}, \bibinfo{author}{Kulcs{\'a}r, B.},
  \bibinfo{author}{Sanchez-Diaz, I.}, \& \bibinfo{author}{Qu, X.}
  (\bibinfo{year}{2022}).
\newblock \bibinfo{title}{Dynamic stochastic electric vehicle routing with safe
  reinforcement learning}.
\newblock {\it \bibinfo{journal}{Transportation Research Part E: Logistics and
  Transportation Review}\/},  {\it \bibinfo{volume}{157}\/},
  \bibinfo{pages}{102496}. \DOIprefix\doi{10.1016/j.tre.2021.102496}.
\bibitem[{Bauer et~al.(2019)Bauer, Tulic \& Scherrer}]{bauer2019traveltime}
\bibinfo{author}{Bauer, D.}, \bibinfo{author}{Tulic, M.}, \&
  \bibinfo{author}{Scherrer, W.} (\bibinfo{year}{2019}).
\newblock \bibinfo{title}{Modelling travel time uncertainty in urban networks
  based on floating taxi data}.
\newblock {\it \bibinfo{journal}{European Transport Research Review}\/},  {\it
  \bibinfo{volume}{11}\/}, \bibinfo{pages}{46}.
  \DOIprefix\doi{10.1186/s12544-019-0381-5}.
\bibitem[{Bomboi et~al.(2022)Bomboi, Buchheim \&
  Pruente}]{bomboi2022stochastic}
\bibinfo{author}{Bomboi, F.}, \bibinfo{author}{Buchheim, C.}, \&
  \bibinfo{author}{Pruente, J.} (\bibinfo{year}{2022}).
\newblock \bibinfo{title}{On the stochastic vehicle routing problem with time
  windows, correlated travel times, and time dependency}.
\newblock {\it \bibinfo{journal}{4OR}\/},  {\it \bibinfo{volume}{20}\/},
  \bibinfo{pages}{217--239}. \DOIprefix\doi{10.1007/s10288-021-00476-z}.
\bibitem[{Elmachtoub \& Grigas(2022)}]{elmachtoub2022smart}
\bibinfo{author}{Elmachtoub, A.~N.}, \& \bibinfo{author}{Grigas, P.}
  (\bibinfo{year}{2022}).
\newblock \bibinfo{title}{Smart ``predict, then optimize''}.
\newblock {\it \bibinfo{journal}{Management Science}\/},  {\it
  \bibinfo{volume}{68}\/}, \bibinfo{pages}{9--26}.
  \DOIprefix\doi{10.1287/mnsc.2020.3922}.
\bibitem[{{European Automobile Manufacturers'
  Association}(2026)}]{acea2026cvreg}
\bibinfo{author}{{European Automobile Manufacturers' Association}}
  (\bibinfo{year}{2026}).
\newblock {\it \bibinfo{title}{New Commercial Vehicle Registrations: Vans
  -8.8\%, Trucks -6.2\%, Buses +7.5\% in 2025}\/}.
\newblock \bibinfo{type}{Technical Report} ACEA.
\newblock \URLprefix
  \url{https://www.acea.auto/cv-registrations/new-commercial-vehicle-registrations-vans-8-8-trucks-6-2-buses-7-5-in-2025/}.
\bibitem[{Gendreau et~al.(2015)Gendreau, Ghiani \&
  Guerriero}]{gendreau2015tdvrp}
\bibinfo{author}{Gendreau, M.}, \bibinfo{author}{Ghiani, G.}, \&
  \bibinfo{author}{Guerriero, E.} (\bibinfo{year}{2015}).
\newblock \bibinfo{title}{Time-dependent routing problems: A review}.
\newblock {\it \bibinfo{journal}{Computers \& Operations Research}\/},  {\it
  \bibinfo{volume}{64}\/}, \bibinfo{pages}{189--197}.
  \DOIprefix\doi{10.1016/j.cor.2015.06.001}.
\bibitem[{Guo et~al.(2019)Guo, Wallace \& Kaut}]{guo2019correlatedvrp}
\bibinfo{author}{Guo, Z.}, \bibinfo{author}{Wallace, S.~W.}, \&
  \bibinfo{author}{Kaut, M.} (\bibinfo{year}{2019}).
\newblock \bibinfo{title}{Vehicle routing with space- and time-correlated
  stochastic travel times: Evaluating the objective function}.
\newblock {\it \bibinfo{journal}{INFORMS Journal on Computing}\/},  {\it
  \bibinfo{volume}{31}\/}, \bibinfo{pages}{654--670}.
  \DOIprefix\doi{10.1287/ijoc.2019.0906}.
\bibitem[{Han et~al.(2025)Han, Yan, Chi \& Park}]{han2025evrpuncertainty}
\bibinfo{author}{Han, B.}, \bibinfo{author}{Yan, Y.}, \bibinfo{author}{Chi,
  T.}, \& \bibinfo{author}{Park, Y.} (\bibinfo{year}{2025}).
\newblock \bibinfo{title}{The electric vehicle routing problem with travel time
  and energy consumption uncertainty}.
\newblock {\it \bibinfo{journal}{Transportation Research Part E: Logistics and
  Transportation Review}\/},  {\it \bibinfo{volume}{202}\/},
  \bibinfo{pages}{104211}. \DOIprefix\doi{10.1016/j.tre.2025.104211}.
\bibitem[{Huang et~al.(2017)Huang, Zhao, Van~Woensel \&
  Gross}]{huang2017pathflexibility}
\bibinfo{author}{Huang, Y.}, \bibinfo{author}{Zhao, L.},
  \bibinfo{author}{Van~Woensel, T.}, \& \bibinfo{author}{Gross, J.-P.}
  (\bibinfo{year}{2017}).
\newblock \bibinfo{title}{Time-dependent vehicle routing problem with path
  flexibility}.
\newblock {\it \bibinfo{journal}{Transportation Research Part B:
  Methodological}\/},  {\it \bibinfo{volume}{95}\/}, \bibinfo{pages}{169--195}.
  \DOIprefix\doi{10.1016/j.trb.2016.10.013}.
\bibitem[{Ichoua et~al.(2003{\natexlab{a}})Ichoua, Gendreau \&
  Potvin}]{ichoua2003timedependent}
\bibinfo{author}{Ichoua, S.}, \bibinfo{author}{Gendreau, M.}, \&
  \bibinfo{author}{Potvin, J.-Y.} (\bibinfo{year}{2003}{\natexlab{a}}).
\newblock \bibinfo{title}{Vehicle dispatching with time-dependent travel
  times}.
\newblock {\it \bibinfo{journal}{European Journal of Operational Research}\/},
  {\it \bibinfo{volume}{144}\/}, \bibinfo{pages}{379--396}.
  \DOIprefix\doi{10.1016/S0377-2217(02)00147-9}.
\bibitem[{Ichoua et~al.(2003{\natexlab{b}})Ichoua, Gendreau \&
  Potvin}]{ichoua2003time}
\bibinfo{author}{Ichoua, S.}, \bibinfo{author}{Gendreau, M.}, \&
  \bibinfo{author}{Potvin, J.-Y.} (\bibinfo{year}{2003}{\natexlab{b}}).
\newblock \bibinfo{title}{Vehicle dispatching with time-dependent travel
  times}.
\newblock {\it \bibinfo{journal}{European Journal of Operational Research}\/},
  {\it \bibinfo{volume}{144}\/}, \bibinfo{pages}{379--396}.
  \DOIprefix\doi{10.1016/S0377-2217(02)00147-9}.
\bibitem[{Jenelius \& Koutsopoulos(2013)}]{JeneliusKoutsopoulos2013}
\bibinfo{author}{Jenelius, E.}, \& \bibinfo{author}{Koutsopoulos, H.~N.}
  (\bibinfo{year}{2013}).
\newblock \bibinfo{title}{Travel time estimation for urban road networks using
  low frequency probe vehicle data}.
\newblock {\it \bibinfo{journal}{Transportation Research Part B:
  Methodological}\/},  {\it \bibinfo{volume}{53}\/}, \bibinfo{pages}{64--81}.
  \DOIprefix\doi{10.1016/j.trb.2013.03.008}.
\bibitem[{Jeong et~al.(2024)Jeong, Ghaddar, Zufferey \&
  Nathwani}]{jeong2024adaptive}
\bibinfo{author}{Jeong, J.}, \bibinfo{author}{Ghaddar, B.},
  \bibinfo{author}{Zufferey, N.}, \& \bibinfo{author}{Nathwani, J.}
  (\bibinfo{year}{2024}).
\newblock \bibinfo{title}{Adaptive robust electric vehicle routing under energy
  consumption uncertainty}.
\newblock {\it \bibinfo{journal}{Transportation Research Part C: Emerging
  Technologies}\/},  {\it \bibinfo{volume}{160}\/}, \bibinfo{pages}{104529}.
  \DOIprefix\doi{10.1016/j.trc.2024.104529}.
\bibitem[{Karimi-Mamaghan et~al.(2022)Karimi-Mamaghan, Mohammadi, Meyer,
  Karimi-Mamaghan \& Talbi}]{karimi2022mlmeta}
\bibinfo{author}{Karimi-Mamaghan, M.}, \bibinfo{author}{Mohammadi, M.},
  \bibinfo{author}{Meyer, P.}, \bibinfo{author}{Karimi-Mamaghan, A.~M.}, \&
  \bibinfo{author}{Talbi, E.-G.} (\bibinfo{year}{2022}).
\newblock \bibinfo{title}{Machine learning at the service of meta-heuristics
  for solving combinatorial optimization problems: A state-of-the-art}.
\newblock {\it \bibinfo{journal}{European Journal of Operational Research}\/},
  {\it \bibinfo{volume}{296}\/}, \bibinfo{pages}{393--422}.
  \DOIprefix\doi{10.1016/j.ejor.2021.04.032}.
\bibitem[{Keskin \& {\c{C}}atay(2016)}]{keskin2016partial}
\bibinfo{author}{Keskin, M.}, \& \bibinfo{author}{{\c{C}}atay, B.}
  (\bibinfo{year}{2016}).
\newblock \bibinfo{title}{Partial recharge strategies for the electric vehicle
  routing problem with time windows}.
\newblock {\it \bibinfo{journal}{Transportation Research Part C: Emerging
  Technologies}\/},  {\it \bibinfo{volume}{65}\/}, \bibinfo{pages}{111--127}.
  \DOIprefix\doi{10.1016/j.trc.2016.01.013}.
\bibitem[{Keskin et~al.(2021)Keskin, {\c{C}}atay \&
  Laporte}]{keskin2021stochasticwaiting}
\bibinfo{author}{Keskin, M.}, \bibinfo{author}{{\c{C}}atay, B.}, \&
  \bibinfo{author}{Laporte, G.} (\bibinfo{year}{2021}).
\newblock \bibinfo{title}{A simulation-based heuristic for the electric vehicle
  routing problem with time windows and stochastic waiting times at recharging
  stations}.
\newblock {\it \bibinfo{journal}{Computers \& Operations Research}\/},  {\it
  \bibinfo{volume}{125}\/}, \bibinfo{pages}{105060}.
  \DOIprefix\doi{10.1016/j.cor.2020.105060}.
\bibitem[{Kucukoglu et~al.(2021)Kucukoglu, Dewil \&
  Cattrysse}]{kucukoglu2021review}
\bibinfo{author}{Kucukoglu, I.}, \bibinfo{author}{Dewil, R.}, \&
  \bibinfo{author}{Cattrysse, D.} (\bibinfo{year}{2021}).
\newblock \bibinfo{title}{The electric vehicle routing problem and its
  variations: A literature review}.
\newblock {\it \bibinfo{journal}{Computers \& Industrial Engineering}\/},  {\it
  \bibinfo{volume}{161}\/}, \bibinfo{pages}{107650}.
  \DOIprefix\doi{10.1016/j.cie.2021.107650}.
\bibitem[{Lera-Romero et~al.(2024)Lera-Romero, Miranda~Bront \&
  Soulignac}]{lera2024bcp}
\bibinfo{author}{Lera-Romero, G.}, \bibinfo{author}{Miranda~Bront, J.~J.}, \&
  \bibinfo{author}{Soulignac, F.~J.} (\bibinfo{year}{2024}).
\newblock \bibinfo{title}{A branch-cut-and-price algorithm for the
  time-dependent electric vehicle routing problem with time windows}.
\newblock {\it \bibinfo{journal}{European Journal of Operational Research}\/},
  {\it \bibinfo{volume}{312}\/}, \bibinfo{pages}{978--995}.
  \DOIprefix\doi{10.1016/j.ejor.2023.06.037}.
\bibitem[{Li et~al.(2021)Li, Knoop \& van Lint}]{li2021dynamicgraph}
\bibinfo{author}{Li, G.}, \bibinfo{author}{Knoop, V.~L.}, \&
  \bibinfo{author}{van Lint, H.} (\bibinfo{year}{2021}).
\newblock \bibinfo{title}{Multistep traffic forecasting by dynamic graph
  convolution: Interpretations of real-time spatial correlations}.
\newblock {\it \bibinfo{journal}{Transportation Research Part C: Emerging
  Technologies}\/},  {\it \bibinfo{volume}{128}\/}, \bibinfo{pages}{103185}.
  \DOIprefix\doi{10.1016/j.trc.2021.103185}.
\bibitem[{Montoya et~al.(2017)Montoya, Gu{\'e}ret, Mendoza \&
  Villegas}]{montoya2017nonlinear}
\bibinfo{author}{Montoya, A.}, \bibinfo{author}{Gu{\'e}ret, C.},
  \bibinfo{author}{Mendoza, J.~E.}, \& \bibinfo{author}{Villegas, J.~G.}
  (\bibinfo{year}{2017}).
\newblock \bibinfo{title}{The electric vehicle routing problem with nonlinear
  charging function}.
\newblock {\it \bibinfo{journal}{Transportation Research Part B:
  Methodological}\/},  {\it \bibinfo{volume}{103}\/}, \bibinfo{pages}{87--110}.
  \DOIprefix\doi{10.1016/j.trb.2017.02.004}.
\bibitem[{Nafstad et~al.(2025)Nafstad, Desaulniers \&
  St{\aa}lhane}]{nafstad2025branch}
\bibinfo{author}{Nafstad, G.~M.}, \bibinfo{author}{Desaulniers, G.}, \&
  \bibinfo{author}{St{\aa}lhane, M.} (\bibinfo{year}{2025}).
\newblock \bibinfo{title}{Branch-price-and-cut for the electric vehicle routing
  problem with heterogeneous recharging technologies and nonlinear recharging
  functions}.
\newblock {\it \bibinfo{journal}{Transportation Science}\/},  {\it
  \bibinfo{volume}{59}\/}, \bibinfo{pages}{628--646}.
\bibitem[{Reijnen et~al.(2024)Reijnen, Zhang, Lau \&
  Bukhsh}]{reijnen2024dralns}
\bibinfo{author}{Reijnen, R.}, \bibinfo{author}{Zhang, Y.},
  \bibinfo{author}{Lau, H.~C.}, \& \bibinfo{author}{Bukhsh, Z.}
  (\bibinfo{year}{2024}).
\newblock \bibinfo{title}{Online control of adaptive large neighborhood search
  using deep reinforcement learning}.
\newblock In {\it \bibinfo{booktitle}{Proceedings of the International
  Conference on Automated Planning and Scheduling}\/} (pp.
  \bibinfo{pages}{475--483}).
\newblock volume~\bibinfo{volume}{34}.
\newblock \DOIprefix\doi{10.1609/icaps.v34i1.31507}.
\bibitem[{Ropke \& Pisinger(2006)}]{ropke2006alns}
\bibinfo{author}{Ropke, S.}, \& \bibinfo{author}{Pisinger, D.}
  (\bibinfo{year}{2006}).
\newblock \bibinfo{title}{An adaptive large neighborhood search heuristic for
  the pickup and delivery problem with time windows}.
\newblock {\it \bibinfo{journal}{Transportation Science}\/},  {\it
  \bibinfo{volume}{40}\/}, \bibinfo{pages}{455--472}.
  \DOIprefix\doi{10.1287/trsc.1050.0135}.
\bibitem[{Sadana et~al.(2025)Sadana, Chenreddy, Delage, Forel, Frejinger \&
  Vidal}]{sadana2025contextual}
\bibinfo{author}{Sadana, U.}, \bibinfo{author}{Chenreddy, A.},
  \bibinfo{author}{Delage, E.}, \bibinfo{author}{Forel, A.},
  \bibinfo{author}{Frejinger, E.}, \& \bibinfo{author}{Vidal, T.}
  (\bibinfo{year}{2025}).
\newblock \bibinfo{title}{A survey of contextual optimization methods for
  decision-making under uncertainty}.
\newblock {\it \bibinfo{journal}{European Journal of Operational Research}\/},
  {\it \bibinfo{volume}{320}\/}, \bibinfo{pages}{271--289}.
  \DOIprefix\doi{10.1016/j.ejor.2024.03.020}.
\bibitem[{Schneider et~al.(2014)Schneider, Stenger \&
  Goeke}]{Schneider2014EVRPTW}
\bibinfo{author}{Schneider, M.}, \bibinfo{author}{Stenger, A.}, \&
  \bibinfo{author}{Goeke, D.} (\bibinfo{year}{2014}).
\newblock \bibinfo{title}{The electric vehicle-routing problem with time
  windows and recharging stations}.
\newblock {\it \bibinfo{journal}{Transportation Science}\/},  {\it
  \bibinfo{volume}{48}\/}, \bibinfo{pages}{500--520}.
  \DOIprefix\doi{10.1287/trsc.2013.0490}.
\bibitem[{Simonelli et~al.(2025)Simonelli, Centofanti, Lepore, Pariota, Marzano
  \& Palumbo}]{simonelli2025cbfr}
\bibinfo{author}{Simonelli, F.}, \bibinfo{author}{Centofanti, F.},
  \bibinfo{author}{Lepore, A.}, \bibinfo{author}{Pariota, L.},
  \bibinfo{author}{Marzano, V.}, \& \bibinfo{author}{Palumbo, B.}
  (\bibinfo{year}{2025}).
\newblock \bibinfo{title}{Data-driven investigation of traffic spatial
  correlation through functional data analysis}.
\newblock {\it \bibinfo{journal}{Transportation Research Part C: Emerging
  Technologies}\/},  {\it \bibinfo{volume}{174}\/}, \bibinfo{pages}{105088}.
  \DOIprefix\doi{10.1016/j.trc.2025.105088}.
\bibitem[{Sun \& Arslan(2025)}]{sun2025contextual}
\bibinfo{author}{Sun, H. J.~N.}, \& \bibinfo{author}{Arslan, O.}
  (\bibinfo{year}{2025}).
\newblock \bibinfo{title}{A contextual framework for learning routing
  experiences in last-mile delivery}.
\newblock {\it \bibinfo{journal}{Transportation Research Part B:
  Methodological}\/},  {\it \bibinfo{volume}{194}\/}, \bibinfo{pages}{103172}.
  \DOIprefix\doi{10.1016/j.trb.2025.103172}.
\bibitem[{Ta{\c{s}} et~al.(2014)Ta{\c{s}}, Dellaert, van Woensel \&
  de~Kok}]{tas2014timedependent}
\bibinfo{author}{Ta{\c{s}}, D.}, \bibinfo{author}{Dellaert, N.},
  \bibinfo{author}{van Woensel, T.}, \& \bibinfo{author}{de~Kok, T.}
  (\bibinfo{year}{2014}).
\newblock \bibinfo{title}{The time-dependent vehicle routing problem with soft
  time windows and stochastic travel times}.
\newblock {\it \bibinfo{journal}{Transportation Research Part C: Emerging
  Technologies}\/},  {\it \bibinfo{volume}{48}\/}, \bibinfo{pages}{66--83}.
  \DOIprefix\doi{10.1016/j.trc.2014.08.007}.
\bibitem[{Tulic et~al.(2014)Tulic, Bauer \& Scherrer}]{tulic2014reliability}
\bibinfo{author}{Tulic, M.}, \bibinfo{author}{Bauer, D.}, \&
  \bibinfo{author}{Scherrer, W.} (\bibinfo{year}{2014}).
\newblock \bibinfo{title}{Link and route travel time prediction including the
  corresponding reliability in an urban network based on taxi floating car
  data}.
\newblock {\it \bibinfo{journal}{Transportation Research Record}\/},  {\it
  \bibinfo{volume}{2442}\/}, \bibinfo{pages}{140--149}.
  \DOIprefix\doi{10.3141/2442-15}.
\bibitem[{Voigt(2025)}]{voigt2025alns}
\bibinfo{author}{Voigt, S.} (\bibinfo{year}{2025}).
\newblock \bibinfo{title}{A review and ranking of operators in adaptive large
  neighborhood search for vehicle routing problems}.
\newblock {\it \bibinfo{journal}{European Journal of Operational Research}\/},
  {\it \bibinfo{volume}{322}\/}, \bibinfo{pages}{357--375}.
  \DOIprefix\doi{10.1016/j.ejor.2024.05.033}.
\bibitem[{Wang et~al.(2025)Wang, Cao, Jiang, Xiang \& Zhang}]{wang2024cevrpdrl}
\bibinfo{author}{Wang, C.}, \bibinfo{author}{Cao, M.}, \bibinfo{author}{Jiang,
  H.}, \bibinfo{author}{Xiang, X.}, \& \bibinfo{author}{Zhang, X.}
  (\bibinfo{year}{2025}).
\newblock \bibinfo{title}{A deep reinforcement learning-based adaptive large
  neighborhood search for capacitated electric vehicle routing problems}.
\newblock {\it \bibinfo{journal}{IEEE Transactions on Emerging Topics in
  Computational Intelligence}\/},  {\it \bibinfo{volume}{9}\/},
  \bibinfo{pages}{131--144}. \DOIprefix\doi{10.1109/TETCI.2024.3444698}.
\bibitem[{Woo et~al.(2024)Woo, Choi, Moura \& Borrelli}]{woo2024ecorouting}
\bibinfo{author}{Woo, S.}, \bibinfo{author}{Choi, E.~Y.},
  \bibinfo{author}{Moura, S.~J.}, \& \bibinfo{author}{Borrelli, F.}
  (\bibinfo{year}{2024}).
\newblock \bibinfo{title}{Saving energy with eco-friendly routing of an
  electric vehicle fleet}.
\newblock {\it \bibinfo{journal}{Transportation Research Part E: Logistics and
  Transportation Review}\/},  {\it \bibinfo{volume}{189}\/},
  \bibinfo{pages}{103644}. \DOIprefix\doi{10.1016/j.tre.2024.103644}.
\bibitem[{{World Economic Forum}(2020)}]{wef2020lastmile}
\bibinfo{author}{{World Economic Forum}} (\bibinfo{year}{2020}).
\newblock {\it \bibinfo{title}{The Future of the Last-Mile Ecosystem:
  Transition Roadmaps for Public- and Private-Sector Players}\/}.
\newblock \bibinfo{type}{Technical Report} World Economic Forum
  \bibinfo{address}{Geneva}.
\newblock \URLprefix
  \url{https://www.weforum.org/reports/the-future-of-the-last-mile-ecosystem/}.
\bibitem[{Xiao et~al.(2021)Xiao, Zhang, Kaku, Kang \& Pan}]{xiao2021electric}
\bibinfo{author}{Xiao, Y.}, \bibinfo{author}{Zhang, Y.}, \bibinfo{author}{Kaku,
  I.}, \bibinfo{author}{Kang, R.}, \& \bibinfo{author}{Pan, X.}
  (\bibinfo{year}{2021}).
\newblock \bibinfo{title}{Electric vehicle routing problem: A systematic review
  and a new comprehensive model with nonlinear energy recharging and
  consumption}.
\newblock {\it \bibinfo{journal}{Renewable and Sustainable Energy Reviews}\/},
  {\it \bibinfo{volume}{151}\/}, \bibinfo{pages}{111567}.
\bibitem[{Yuan et~al.(2026)Yuan, Wang, Tian, Zhang, Zheng, Wu \&
  Gao}]{yuan2026evrptwbsu}
\bibinfo{author}{Yuan, Z.}, \bibinfo{author}{Wang, T.}, \bibinfo{author}{Tian,
  J.}, \bibinfo{author}{Zhang, J.}, \bibinfo{author}{Zheng, J.},
  \bibinfo{author}{Wu, J.}, \& \bibinfo{author}{Gao, Z.}
  (\bibinfo{year}{2026}).
\newblock \bibinfo{title}{Mitigate the range anxiety: two-stage optimization
  for the electric vehicle routing problem with time windows and battery status
  uncertainty}.
\newblock {\it \bibinfo{journal}{Transportation Research Part E: Logistics and
  Transportation Review}\/},  {\it \bibinfo{volume}{205}\/},
  \bibinfo{pages}{104510}. \DOIprefix\doi{10.1016/j.tre.2025.104510}.
\bibitem[{Zhan et~al.(2013)Zhan, Hasan, Ukkusuri \&
  Kamga}]{ZhanHasanUkkusuriKamga2013}
\bibinfo{author}{Zhan, X.}, \bibinfo{author}{Hasan, S.},
  \bibinfo{author}{Ukkusuri, S.~V.}, \& \bibinfo{author}{Kamga, C.}
  (\bibinfo{year}{2013}).
\newblock \bibinfo{title}{Urban link travel time estimation using large-scale
  taxi data with partial information}.
\newblock {\it \bibinfo{journal}{Transportation Research Part C: Emerging
  Technologies}\/},  {\it \bibinfo{volume}{33}\/}, \bibinfo{pages}{37--49}.
  \DOIprefix\doi{10.1016/j.trc.2013.04.001}.
\bibitem[{Zhang et~al.(2021)Zhang, Wallace, Guo, Dong \&
  Kaut}]{zhang2021scenario}
\bibinfo{author}{Zhang, D.}, \bibinfo{author}{Wallace, S.~W.},
  \bibinfo{author}{Guo, Z.}, \bibinfo{author}{Dong, Y.}, \&
  \bibinfo{author}{Kaut, M.} (\bibinfo{year}{2021}).
\newblock \bibinfo{title}{On scenario construction for stochastic shortest path
  problems in real road networks}.
\newblock {\it \bibinfo{journal}{Transportation Research Part E: Logistics and
  Transportation Review}\/},  {\it \bibinfo{volume}{154}\/},
  \bibinfo{pages}{102410}. \DOIprefix\doi{10.1016/j.tre.2021.102410}.
\bibitem[{Zhou et~al.(2025)Zhou, Lischka, Kulcs{\'a}r, Wu, Chehreghani \&
  Laporte}]{zhou2025learning}
\bibinfo{author}{Zhou, F.}, \bibinfo{author}{Lischka, A.},
  \bibinfo{author}{Kulcs{\'a}r, B.}, \bibinfo{author}{Wu, J.},
  \bibinfo{author}{Chehreghani, M.~H.}, \& \bibinfo{author}{Laporte, G.}
  (\bibinfo{year}{2025}).
\newblock \bibinfo{title}{Learning for routing: A guided review of recent
  developments and future directions}.
\newblock {\it \bibinfo{journal}{Transportation Research Part E: Logistics and
  Transportation Review}\/},  {\it \bibinfo{volume}{202}\/},
  \bibinfo{pages}{104278}.

\end{thebibliography}


\appendix
\makeatletter
\@addtoreset{figure}{section}
\@addtoreset{table}{section}
\makeatother
\setcounter{figure}{0}
\setcounter{table}{0}

\section{Algorithm operators}

\label{app:alns_operators}

\input{figures/appendix_alns_operators_2}

\section{Supplementary Traffic and Routing Diagnostics}
\label{app:traffic_learning}

\subsection{Historical Travel-Time Profiles}
\label{app:traffic_profiles}

\begin{figure}[h!]
\centering
\includegraphics[width=\linewidth]
{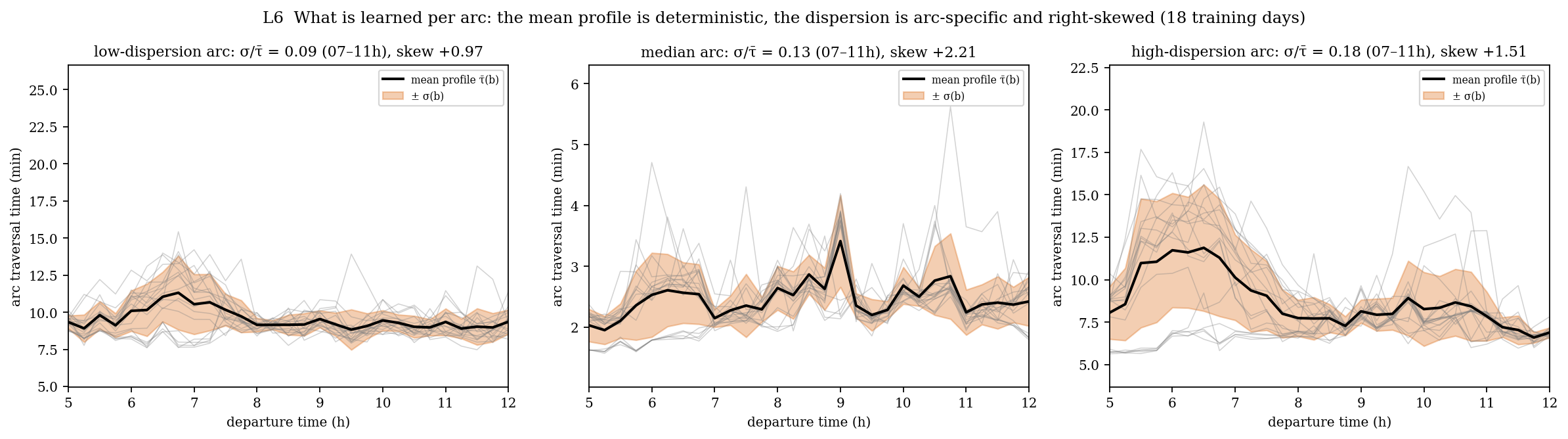}
\caption{Historical travel-time profiles for
three selected routing arcs with low, median,
and high relative dispersion. Gray lines show
individual training-day observations, black
lines the estimated mean profiles, and shaded
regions the mean plus or minus one standard
deviation.}
\label{fig:app_arc_profiles}
\end{figure}

Figure~\ref{fig:app_arc_profiles} illustrates
historical travel-time variation for three
representative routing arcs with different
levels of relative dispersion. The individual
training-day profiles are shown alongside
their estimated mean and standard deviation.
These examples illustrate the information
captured by the arc-specific uncertainty
estimates used in the planning framework.

\subsection{Departure-Time Selection in the
Motivating Example}
\label{app:departure_example}

\begin{figure}[h!]
\centering
\includegraphics[width=\linewidth]
{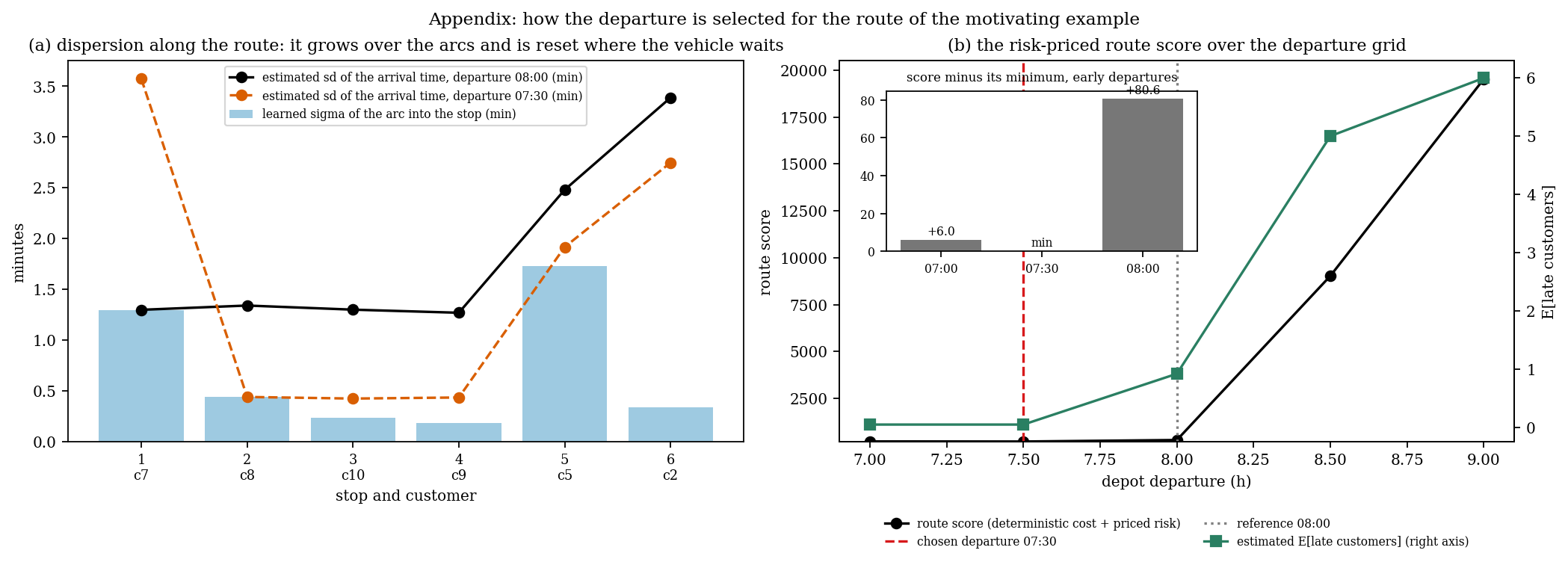}
\caption{Detailed risk evaluation for the
six-customer route in the motivating example.
(a) Estimated arrival-time standard deviations
along the route for departures at 07:30 and
08:00, together with the learned dispersion
of incoming arcs. (b) Risk-aware route score
and expected late customer visits across the
departure grid, with an inset showing score
differences among earlier departures.}
\label{fig:app_departure_selection}
\end{figure}

Figure~\ref{fig:app_departure_selection}
provides additional detail for the
motivating route.
It shows the propagation of arrival-time
uncertainty under alternative departure
times and the risk-aware score used to
select the route's departure time.

\section{Illustrative Route Adaptations under
Learned Traffic Uncertainty}
\label{app:scenario_route_maps}

This appendix illustrates how deterministic
and uncertainty-aware planning can produce
different routing and departure-time decisions
on the EUR road network. The examples compare
D-Depart and L-Depart under tight customer
time windows and binding battery constraints.
Both approaches use the same expected
travel-time profiles and ALNS configuration,
but L-Depart additionally incorporates learned
travel-time uncertainty.

The maps show planned routes evaluated under
one held-out traffic day. For each example,
we also report the mean numbers of late
customer visits and infeasible routes across
all seven held-out days. These selected
instances illustrate different operational
outcomes rather than the average effect
of learning, which is established by the
matched comparisons in
Section~\ref{sec:computational_results}.

\begin{figure}[htbp]
\centering
\includegraphics[width=\textwidth]
{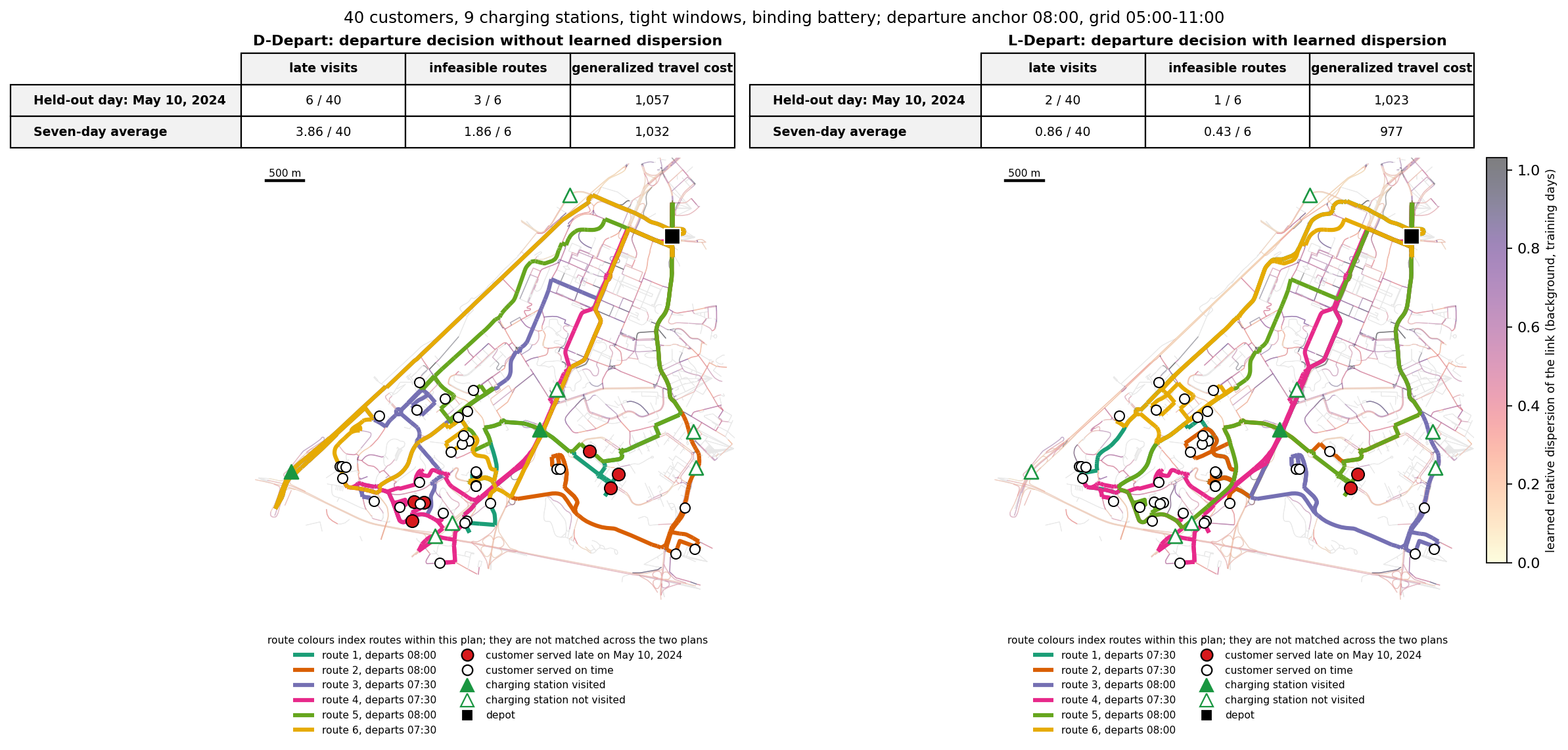}
\caption{Comparison of D-Depart (left) and L-Depart (right) for a 40-customer instance with tight time windows and binding battery constraints. On May 10, 2024, late visits decrease from six to two and infeasible routes from three to one. Across seven held-out days, mean late visits decrease from 3.86 to 0.86, infeasible routes from 1.86 to 0.43, and generalized travel cost from 1032 to 978. Route colors distinguish vehicles within each plan but are not matched across plans. The background shows learned relative travel-time dispersion.}
\label{fig:app_route_improvement}
\end{figure}

\begin{figure}[htbp]
\centering
\includegraphics[width=\textwidth]
{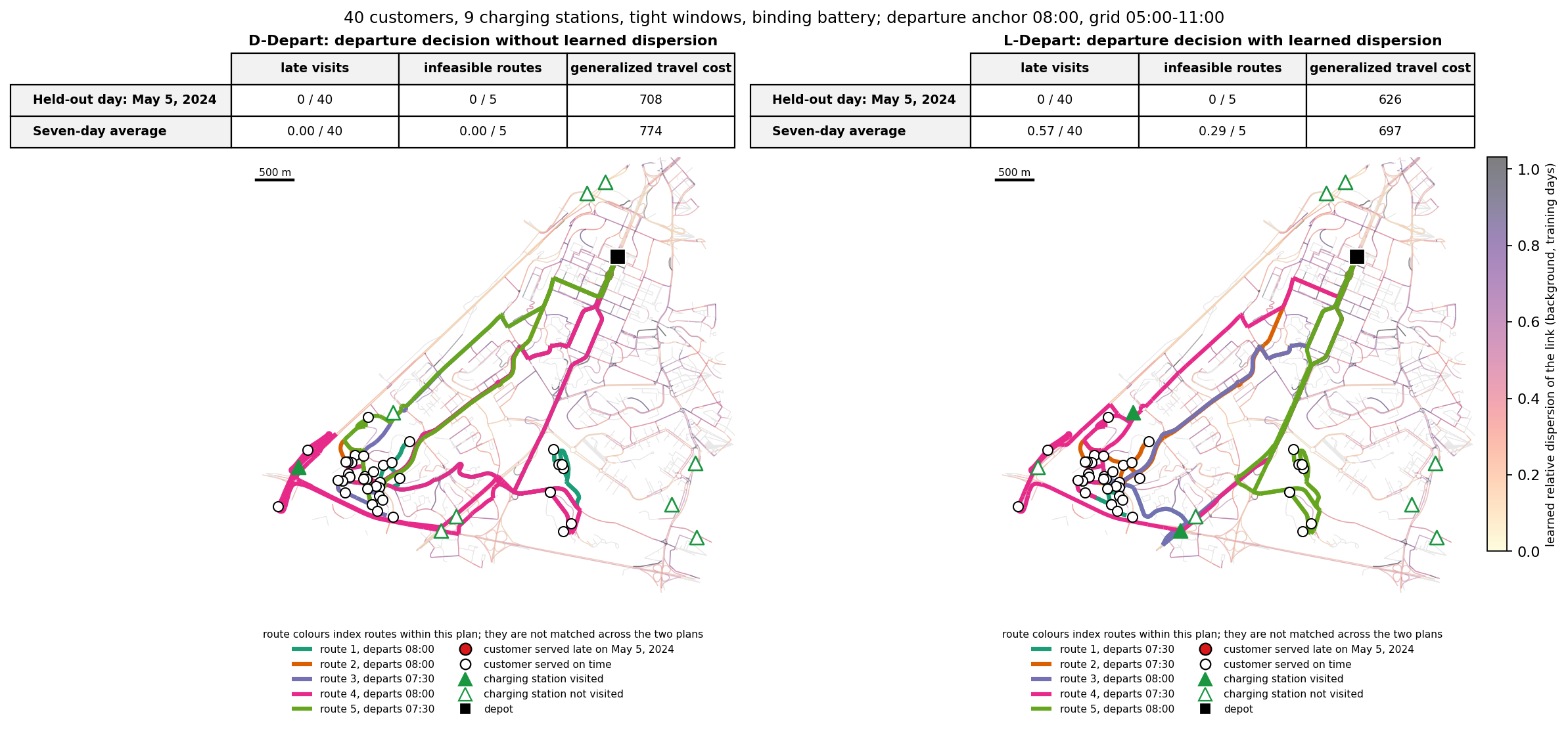}
\caption{Comparison of D-Depart (left) and L-Depart (right) for a 40-customer instance with tight time windows and binding battery constraints. Both policies serve all customers on time on May 5, 2024. Across seven held-out days, D-Depart records no late visits or infeasible routes, while L-Depart averages 0.57 and 0.29, respectively. However, mean generalized travel cost decreases from 774 to 697. This illustrates that learning does not always improve reliability. Route colors distinguish vehicles within each plan but are not matched across plans.}
\label{fig:app_route_counterexample}

\end{figure}

\end{document}